\documentclass[10pt]{amsart}
\usepackage[T1]{fontenc}

\usepackage{amsmath}
\usepackage{amsthm}
\usepackage[utf8]{inputenc}
\usepackage{amsfonts}
\usepackage{hyperref}
\usepackage{amssymb}
\usepackage{stackrel}
\usepackage[english]{babel}
\usepackage{url}
\usepackage{array}
\usepackage{xcolor}
\usepackage{tikz-cd}
\usepackage[cmtip, all]{xy}
\usepackage{comment}
\usepackage{csquotes}
\usepackage[
style=alphabetic, 
sorting=nyt, maxcitenames=7,
mincitenames=1, maxnames=7, abbreviate=true, block=space]{biblatex}
\DeclareFieldFormat[article]{volume}{#1}
\DeclareFieldFormat[article]{number}{\mkbibparens{#1}}

\renewbibmacro*{volume+number+eid}{%
  \printfield{volume}%
  \printfield{number}%
  \setunit{\addcomma\space}%
  \printfield{eid}}

\newtheorem{theorem}{Theorem}[section]
\newtheorem{introtheorem}{Theorem}

\newtheorem{thm}[theorem]{Theorem}

\newtheorem{prop}[theorem]{Proposition}
\newtheorem{lem}[theorem]{Lemma}
\newtheorem{cor}[theorem]{Corollary}
\theoremstyle{definition}
\newtheorem{defn}[theorem]{Definition}

\newtheorem{constr}[theorem]{Construction}

\newtheorem{rem}[theorem]{Remark}

\numberwithin{equation}{section}
\DeclareMathOperator{\Spec}{Spec}

\newcommand{\thmref}[1]{Theorem~\ref{#1}}

\newcommand{\lemref}[1]{Lemma~\ref{#1}}
\newcommand{\propref}[1]{Proposition~\ref{#1}}
\newcommand{\corref}[1]{Corollary~\ref{#1}}

\newcommand{\defnref}[1]{Definition~\ref{#1}}

\renewcommand{\eqref}[1]{(\ref{#1})}
\newcommand{\constrref}[1]{Construction~\ref{#1}}

\newcommand{\cl}{{\rm cl}}

\newcommand{\CH}{{\rm CH}}

\newcommand{\surj}{\twoheadrightarrow}
\newcommand{\red}{{\rm red}}

\newcommand{\Pic}{{\rm Pic}}
\newcommand{\End}{{\rm End}}
\newcommand{\Hom}{{\rm Hom}}

\newcommand{\Dperf}{\mathbf{D}_{\mathrm{perf}}}
\newcommand{\Symm}{{\rm Symm}^*}
\newcommand{\loc}{{\rm loc}}

\newcommand{\0}{\emptyset}

\newcommand{\sE}{{\mathcal E}}
\newcommand{\sF}{{\mathcal F}}

\newcommand{\sL}{{\mathcal L}}
\newcommand{\sM}{{\mathcal M}}
\newcommand{\sN}{{\mathcal N}}
\newcommand{\sO}{{\mathcal O}}

\newcommand{\sW}{{\mathcal W}}
\newcommand{\sX}{{\mathcal X}}
\newcommand{\sY}{{\mathcal Y}}

\newcommand{\A}{{\mathbb A}}

\newcommand{\G}{{\mathbb G}}

\renewcommand{\P}{{\mathbb P}}
\newcommand{\Q}{{\mathbb Q}}

\newcommand{\V}{{\mathbb V}}

\newcommand{\Z}{{\mathbb Z}}

\newcommand{\BM}{{\operatorname{BM}}}

\renewcommand{\det}{\operatorname{det}}

\newcommand{\colim}{{\mathop{\rm colim}}}

\renewcommand{\dim}{{\operatorname{\rm dim}}}

\renewcommand{\sp}{{\operatorname{sp}}}

\newcommand{\Sm}{{\mathbf{Sm}}}

\newcommand{\Sym}{{\operatorname{Sym}}}

\newcommand{\SH}{{\operatorname{SH}}}

\newcommand{\Aut}{{\operatorname{Aut}}}

\newcommand{\GL}{\operatorname{GL}}
\newcommand{\SL}{{\operatorname{SL}}}

\newcommand{\vir}{\text{\it vir}}

\newcommand{\Map}{{\operatorname{Map}}}

\newcommand{\ind}[1]{}

\newcommand{\inp}[1]{}

\newcommand{\EM}{{\operatorname{EM}}}

\newcommand{\sEnd}{\sEnd}

\newcommand{\Ccoh}{\mathrm{H}^\bullet}

\newcommand{\Chom}{\mathrm{H}_\bullet}
\newcommand{\St}{\mathrm{St}}
\newcommand{\Grp}{\mathrm{Grp}}

\begin{document}

	\title[]{Quadratic localization for DM stacks}

\author{Marc~Levine}
\address{Marc Levine\\
Universit\"at Duisburg-Essen,
Fakult\"at Mathematik, Campus Essen, 45117 Essen, Germany}
\email{marc.levine@uni-due.de}

\author{Charanya Ravi}
\address{Charanya Ravi\\
School of Mathematics\\
Tata Institute of Fundamental Research\\
Homi Bhabha Road, Colaba\\
Mumbai 400005, India}
\email{cravi@math.tifr.res.in} 


\date{\today}

\begin{abstract} Let $N$ be the normalizer of the diagonal torus in $\SL_2$. Following the methods developed in \cite{constack, AKLPR-virloc}, we generalize the concentration theorem of \cite{Levine} to a concentration theorem for $N$-equivariant Witt sheaf Borel-Moore homology for algebraic stacks, and generalize the virtual localization formula of \cite{Levine-virloc} to a virtual localization formula for virtual classes in $N$-equivariant Witt sheaf Borel-Moore homology for DM stacks.
    
\end{abstract}

\maketitle
\tableofcontents
\section*{Introduction}
The method of   $(S^1)^n$ localization for cohomology was introduced by Borel \cite[Chap. IV, XII, XIII]{BorelSem}, with   versions for topological $K$-theory by Atiyah-Segal \cite[Prop. 4.1]{Segal}, and later refinements for cohomology  by Atiyah-Bott \cite{AB} and Berline-Vergne \cite{BV}. The Bott residue formula \cite{Bott} gives an efficient method for computing torus-equivariant characteristic classes of torus-equivariant  vector bundles in terms of data living on the fixed-point locus. 

Thomason \cite[Th\'eor\`em 2.1]{ThomasonLefschetz} proves an analog  for   $\G_m^n$-equivariant algebraic $K$-theory of the Atiyah-Segal result. The first algebraic versions of the  results for cohomology are based on the ``algebraic Borel construction" of the equivariant Chow groups, first introduced by Totaro in the case of $\CH^*(BG)$, then extended to the Edidin-Graham equivariant Chow groups $\CH_*^G(X)$ for a $k$-scheme $X$ with action of a linear algebraic group $G$. For localization,   the localization theorem and residue formula of Edidin-Graham \cite{EGLoc}  are direct analogs of the results in the  topological setting, although the order of proof is now reversed: the residue formula is proved using  the localization to the fixed points and an excess intersection formula. One can view  the equivariant Chow groups $\CH_*^G(X)$ as the Chow groups of the quotient stack $[X/G]$; an extension  to Artin stacks, and a localization theorem for a DM stack with $\G_m^n$ action was given by  Kresch \cite{Kresch}. 

Graber and Pandharipande \cite{GP} extend the Bott residue formula to a {\em virtual localization} formula. Let $T:=\G_m$ act on some finite-type $k$-scheme $X$.  Given a $T$-equivariant perfect obstruction theory $\phi:\sE\to L_{X/k}$ on $X$, one has the Behrend-Fantechi $T$-equivariant   virtual fundamental class $[X,\phi]^\vir$ living in the $T$-equivariant Chow group $\CH_r^T(X)$ of Totaro and Edidin-Graham, with $r$ the virtual rank of $\sE$. 

The Graber-Pandharipande virtual localization formula expresses  $[X,\phi]^\vir$ in terms of data concentrated on the $T$-fixed locus $i:X^T\to X$ as follows. One decomposes $i^*\sE$ into its fixed and moving parts $i^*\sE^\mathfrak{f}\oplus i^*\sE^\mathfrak{m}$ with respect to the $T$-action, $\phi^\mathfrak{f}:i^*\sE^\mathfrak{f}\to L_{X^T}=i^*L_X^\mathfrak{f}$ is the induced perfect obstruction theory on $X^T$ and (after suitable localization) we have the $T$-equivariant Euler class $e^T(\sN_i)$, where $\sN_i$ is the  conormal  complex $i^*\sE^\mathfrak{m}[-1]$. The identity
\[
[X,\phi]^\vir=i_*([X^T,\phi^\mathfrak{f}]^\vir\cap e^T(\sN_i)^{-1}))
\]
takes places in a localization $\CH^T(X^T)[P^{-1}]$ with respect to some non-zero  $P=mt\in \CH^*(BT)\simeq \Z[t]$, with $t$ the equivariant Chern class $c_1(O_{B\G_m}(1))$.  The localization is required, first of all, so that the push forward $i_*:\CH_*^T(X^T)\to \CH_*^T(X)$ induces an isomorphism  $i_*:\CH_*^T(X^T)[P^{-1}]\xrightarrow{\sim} \CH_*^T(X)[P^{-1}]$ (the concentration theorem) and secondly, so that $e^T(\sN_i)$ is defined and invertible. This can be viewed as a generalization of the Bott residue formula for the usual fundamental class $[X]\in \CH_{\dim X}(X)$ in case $X$ is smooth, taking $\phi:\sE=\Omega_{X/k}\xrightarrow{\sim} L_{X/k}$, for then $[X]=[X,\phi]^\vir$,  $[X^T,\phi^\mathfrak{f}]^\vir=[X^T]$, $\sN_i$ is the usual conormal sheaf and $e^T(\sN_i)$ is the $T$-equivariant Euler class of the normal bundle $N_i:=\V(\sN_i)$.

Sch\"urg-To\"en-Vezzosi \cite{STV} show how a quasi-smooth morphism of derived stacks leads to a relative perfect obstruction theory for the classical truncations.
Given quasi-smooth morphism $\sX\to \sY$ with classical truncation $X\to Y$, and using the motivic stable homotopy category for derived stacks, with its six-functor formalism, the virtual fundamental class for the classical truncations is realized as the fundamental class of the quasi-smooth morphism $\sX\to \sY$. The quasi-smooth condition says that the cotangent complex $L_{\sX/\sY}$ is a perfect complex of Tor amplitude $[-1,1]$ and the canonical map $\phi:i^*L_{\sX/\sY}\to L_{X/Y}$ gives a relative perfect obstruction theory on the Artin stack $X$ over $Y$. 

 The motivic stable homotopy category  has a six-functor formalism,   developed for $\SH(-)$ on schemes (over a reasonable base-scheme) in \cite{Ayoub, CD, Hoyois6Ops}; the theory was extended to categories of stacks, via the  {\em lisse-extension}, in a number of works, such as \cite{HM, Chowdhury, ChowdhuryDAngelo, DS, Khan-Weavelisse, KR-lisse, KR-coh, LiuZheng2012, ScholzeSixFunctor}. Khan \cite{Khan-Intersection} shows how the six-functor formalism and the fact that $\sX\to \sY$ is quasi-smooth gives rise to a {\em fundamental class} $\eta_{\sX/\sY}$ in the $E$-valued motivic Borel-Moore homology $\Chom^{\BM}(\sX/\sY, L_{\sX/sY})$ , generalizing the construction in the setting  of schemes due to D\'eglise-Jin-Khan \cite{DJK}. The closed immersions $i:X\to \sX$, $i':Y\to \sY$ induce an isomorphism $i_*: \Chom^{\BM}(X/Y, i^*L_{\sX/sY})\to \Chom^{\BM}(\sX/\sY; L_{\sX/sY})$,  giving the associated virtual fundamental class 
 \[
 [X,\phi]^\vir:=(i_*)^{-1}(\eta_\sX)\in  \Chom^{\BM}(X/Y, i^*L_{\sX/sY}). 
 \]
 In case the motivic ring spectrum $E$ is $H\Z$, representing motivic cohomology, one recovers the Behrend-Fantechi relative virtual class in $\CH_*(X/Y)$

If the derived enhancement $\sX$ admits a $T:=\G_m$-action, one can extend this to the $T$-equivariant setting, and one can ask for a corresponding virtual localization theorem.  For $\sX$ quasi-smooth, the quotient stack $[\sX/T]$ is quasi-smooth and applying the theory to  $[\sX/T]$ and $[X/T]$ gives the $T$-equivariant fundamental class $\eta_\sX^T$, which is the  $T$-equivariant virtual class for $X$, living in the $T$-equivariant Borel-Moore homology of $X$ (with respect to a given commutative ring spectrum $E\in \SH(k)$). There is a technical issue in properly defining the $T$-fixed substack of $\sX$, which necessitates a reparametrization $T'\surj T$, i.e., a surjective homomorphism from another torus $T'\simeq\G_m$, and gives us the {\em homotopy fixed substack} $\epsilon:\sX^{hT'} \hookrightarrow \sX$, a closed substack of $\sX$ with suitable properties. The fixed substack $\sX^{hT'}$ is also quasi-smooth, but the morphism $\epsilon$ is only 2-quasi-smooth, meaning that the relative cotangent complex $L_\epsilon$ is perfect of Tor-amplitude $\ge -2$. This creates a problem, as the conormal  complex $\sN_\epsilon:=L_\epsilon[-1]\simeq \epsilon^*L_\sX^\mathfrak{m}$ is perfect of Tor-amplitude $\ge -1$. One does have a general homotopy invariance property, but only for perfect $\sF$ of non-negative Tor-amplitude \cite[Proposition 2.20]{Khan-Intersection}, so the usual construction of the Euler class, relying on homotopy invariance, no longer applies. In \cite[Corollary B]{AKLPR-virloc}, it is shown that, after  a suitable localization, one does achieve homotopy invariance in the case at hand, enabling the construction of the Gysin morphism and Euler class, and, after a reparametrization, one arrives at the virtual localization formula 
\[
\eta^T_\sX
= \epsilon_*\bigl(
\eta^T_{\sX^{hT'}}
\cap e^T_\loc\bigl(\sN_\epsilon\bigr)^{-1}
\bigr)
\]
in
\(
\Chom^{\BM,T}(\sX, L_\sX)[P^{-1}].
\)

The treatment in \cite{constack, AKLPR-virloc} is for a $\Q$-linear oriented spectrum, for which the twist by $L_\sX$ is identified with a Tate twist, but the  concentration theorem and the virtual localization formula for a torus action is valid for Borel-Moore homology with general coefficients, as stated above. For non-oriented spectra, the identity will still hold, but the localization may turn out to give an identity in the 0-group. This is the case if one attempts $T$-localization or $T$-virtual localization for Borel-Moore homology with coefficients in an $\SL$-oriented spectrum $E\in \SH(k)$ on which the stable algebraic Hopf map $\eta\in \pi_{1,1}(k)$ acts invertibly (an {\em $\SL_\eta$-oriented theory}). Indeed, for such $E$, the  1st Chern class $c_1(O_{B\G_m}(1))$ is zero in $E(B\G_m, \sO_{B\G_m}(1))$, \cite[Theorem 1.3]{AnanSL}, so localization with respect to a non-constant $P$ as above reduces everything to zero. 

One can however replace $\G_m$ with the normalizer $N$ of the diagonal torus $T\subset \SL_2$. $N$ is generated by $T$ and a 4-torsion element $\sigma$, 
\[
N=\left\langle T, \sigma:=\begin{pmatrix}0&1\\-1&0\end{pmatrix}\right\rangle,
\]
and fits into the non-split extension
\[
1\to T\to N\to \{\pm1\}\to 1.
\]
The $N$-equivariant theory for $E$ the Eilenberg-MacLane spectrum $\EM(\sW_*)$ was worked out in detail in \cite{Levine}. Here $\EM(\sW_*)$ is the $\SL_\eta$-oriented ring spectrum  representing cohomology with coefficients in the sheaf $\sW$ of Witt rings on $\Sm/k$; the $N$-equivariant theory for a general $\SL_\eta$-oriented spectrum is discussed in \cite{DAngeloKW}. We have  the rank two locally free sheaf $\tilde{\sO}(1)$ on $BN$ given by the representation $N\subset \SL_2\subset \GL_2$, whose  (non-zero!) Euler class $e(\tilde{\sO}(1))\in H^2(BN, \sW)$ plays the role for the $N$-equivariant theory that $c_1(O(1))\in \CH^1(BT)$ does in the $T$-equivariant setting. For $N$-equivariant Witt sheaf Borel-Moore homology  on quasi-projective $k$-schemes, the localization to the $T$-fixed points and a version of the Bott residue formula is given in \cite[Theorems 9.4,  9.10]{Levine},  and a virtual localization theorem for $N$-equivariant perfect obstruction theories is proven in \cite[Theorem 1]{Levine-virloc}. These results have been extended in \cite{DAngeloKW, DAngeloVIr} to $E$-Borel-Moore homology for $E\in \SH(k)$ an $\SL_\eta$-oriented spectrum. 

The Euler class $e:=e(\tilde{\sO}(1))\in H^2(BN, \sW)$ is not quite a non-zero divisor: there is a single element $q\in H^0(BN, \sW)$ such that  the $e$-torsion subgroup of $H^*(BN, \sW)$ is exactly the $W(k)$-submodule generated by $q+1$.  By Pfister's theorem, the map $W(k)\to W(k)\otimes_\Z\Q$ has kernel exactly the 2-primary torsion subgroup of $W(k)$, and one retains all information in $W(k)$ given by signature maps with respect to total orders on $k$. Thus, in practice, one looses the 2-primary torsion information in $W(k)$, but one can often recover a good deal of useful information even after localization with respect to $\Q[e,e^{-1}]$.

Here, we promote the concentration theorem of \cite{Levine} to an $N$-equivariant concentration theorem for Witt sheaf Borel-Moore homology  on derived stacks. The approach to $N$-equivariant virtual localization in \cite{Levine-virloc} is in direct parallel with the arguments used by Graber-Pandharipande, but in this paper, we use instead the approach via quasi-smooth derived stacks from \cite{AKLPR-virloc}. This yields our main result,  a virtual localization theorem for Witt sheaf Borel-Moore homology on DM stacks.
\begin{introtheorem}[Virtual localization formula]\label{introthm:VirtLoc}
Let $X$ be a quasi-smooth, derived Deligne-Mumford stack over $k$ with an $N$-action. Let $L_X$ denote the $N$-equivariant cotangent complex of $X$ over $k$. 
Then there exist a reparametrization $T' \twoheadrightarrow T$ of $T$ with canonical $N$-equivariant closed immersion $\epsilon: X^{hT'} \to X$, and conormal complex $\sN_\epsilon:=L_\epsilon[-1]$ such that:
\[
\eta^N_X = \epsilon_* (\eta^N_{X^{hT'}} \cap e^N_\loc(\sN_\epsilon)^{-1})
\]
in $\Chom^{\BM,N}(X, \sW(\det L_X))_{\Q[e,e^{-1}]}$.
\end{introtheorem}

To give an overview of the paper, we begin with a recap of the basic constructions and properties of equivariant Witt sheaf cohomology and Borel-Moore homology in \S\ref{sec:Prelim}. In \S\ref{sec:Concentration} we extend the localization/concentration theorem for $N$-equivariant Witt sheaf Borel-Moore homology and cohomology for schemes to derived algebraic stacks, \thmref{thm:Witt-concentration}.  
In \corref{cor:conc.-0-section} we prove the first in a series of concentration results for the zero-section of an abelian cone. In \S\ref{sec:LocEuler}, we use the concentration theorem to allow us to invert suitable Euler classes after localization, and to prove a version of homotopy invariance after localization,  \corref{cor:loc-htpy-inv}. This enables the construction~\ref{constr:0!-euler-class} of a localized Euler class for certain perfect complexes, as well as a localized Gysin map (see \S\ref{subsec:LocGysin} for these constructions and their basic properties). These  follow the line used for the $T$-equivariant case in \cite{AKLPR-virloc}. We recall the definition of the homotopy $T$-fixed substack and its reparametrizations, and  prove our main result, the $N$-equivariant virtual localization formula for DM stacks, \thmref{introthm:VirtLoc}, in \S\ref{sec:VirtLocFormula}, \thmref{thm:VirtLoc}. 
\\[5pt]
{\bf Notations and conventions}\\[2pt]
Unless explicitly stated to the contrary, by a derived algebraic stack $X$ over a scheme $B$, we will always assume that $B$ is noetherian, $X$ is of finite type over $B$ and has quasi-compact and separated diagonal of finite presentation. In particular, $X$ is of finite presentation over $B$, the classical truncations are noetherian, and their inertia morphisms are quasi-compact, separated and of finite presentation.

Given a derived algebraic stack $X$ over $B$ with an action $\rho:G\times_B X\to X$ by a group-scheme $G$ over $B$ (more precisely, a map of simplicial objects $B_\bullet G\to B_\bullet\underline{\End}_B(X)$), recall that a $G$-linearization of  a quasi-coherent sheaf $\sF$ on $X$ is an isomorphism $\mu:p_2^*\sF\xrightarrow{\sim} \rho^*\sF$, endowed with associativity and unit equivalences and higher coherences; this is the same thing as a quasi-coherent sheaf on the quotient stack $[X/G]$, see  \cite[Section 2.3, Examples 2.17, 2.18]{Khan2025DAG}  for details. We call a quasi-coherent sheaf on $X$ with a $G$-linearization a $G$-equivariant quasi-coherent sheaf on $X$.  
\\[5pt]
{\bf Acknowledgements}\\[2pt]
The second author would like to thank her coauthors of \cite{AKLPR-virloc}, as some of the techniques used in this paper are inspired by their joint work. She gratefully acknowledges the support provided by the ANRF PM Early Career Research Grant ANRF/ECRG/2024/001733/PMS and the Department of Atomic Energy, Government of India, under Project No. RTI 4014.

\section{A r\'esum\'e of equivariant Witt (co)homology}\label{sec:Prelim}
\subsection{Equivariant Witt (co)homology}
Let $k$ be a field of characteristic $\neq 2$. 
Let $G$ be a smooth affine group scheme over $k$, and let $X$ be a derived algebraic stack over $k$ with a $G$-action; we assume that $X$ is of finite type over $k$ and has a quasi-compact and separated diagonal.
We briefly recall the definition of $G$-equivariant Witt sheaf Borel--Moore  homology and Witt sheaf cohomology of algebraic stacks, along with their basic functorialities.

The $G$-equivariant stable $\infty$-category of motivic spectra $\SH^G_\triangleleft(X)$ denotes the lisse-extended stable $\infty$-category $\SH^\triangleleft([X/G])$ over the derived algebraic stack $[X/G]$ (see, for example, \cite[\S 6]{KR-lisse}).
When $X$ is a classical scheme and $G = \{e\}$ is the trivial group, this coincides with the ordinary stable $\infty$-category of motivic spectra $\SH(X)$ (see, for example, \cite[App.~C]{Hoyois}).
The six functor formalism on $\SH(-)$ extends to the lisse extension $\SH^\triangleleft(-)$ by \cite{ChowdhuryDAngelo, Khan-Weavelisse}. Note that for $X$ a scheme,  $\SH^G_\triangleleft(X)$ is not the same as Hoyois' $G$-equivariant motivic stable $\infty$-category $\SH^G(X)$ \cite{Hoyois6Ops}.

We recall Morel's homotopy $t$-structure on $\SH(k)$, with heart $\SH(k)^\heartsuit$ \cite[\S 5.2]{Morel}. We have the homotopy module $\sW_*$ with $\sW_n=\sW$, the sheaf of Witt groups, giving the corresponding $\P^1$-spectrum $\EM(\sW_*)\in \SH(k)^\heartsuit$ representing Witt-sheaf cohomology on the category of smooth finite-type $k$-schemes, $\Sm_k$,  as constructed in \cite[\S 5, 6]{Morel} (see also \cite[\S 6]{Levine-virloc}). Explicitly, we have the isomorphism
\[
\EM(\sW_*)^{a,b}(X)\simeq H^{a-b}(X, \sW),
\]
natural in $X\in \Sm_k$.

Let $p_{[X/G]} \colon [X/G] \to \Spec(k)$ denote the structure morphism. We denote by $\EM_{G,X}(\sW_*)$ the pullback $p_{[X/G]}^*\EM(\sW_*)$ of $\EM(\sW_*)$ to $\SH^G_\triangleleft(X)$, and for $X =\Spec k$, write this as   $\EM_{G,k}(\sW_*) \in \SH^G_\triangleleft(k)$. 
A $G$-equivariant invertible sheaf $\sL$ on $X$ gives us  $\sL - \sO_X \in \mathrm{K}^G(X)$, and we  define the $G$-equivariant twisted Witt-sheaf cohomology groups by
\[
\EM(\sW_*)^{a,b}_G (X, \sL - \sO_X)
:=  \Hom_{\SH^G_\triangleleft(X)}(\mathbf{1}_X, \Sigma^{a,b} \Sigma^{\sL - \sO_X} \EM_{G,X}(\sW_*)),
\]

For a $G$-equivariant morphism $f \colon X \to Y$ of derived algebraic stacks with $G$-action,  we define the $G$-equivariant Borel-Moore homology of $X$ over $Y$ by
\[
\EM(\sW_*)^{\BM,G}_{a,b} (X/Y, \sL-\sO_X):=\Hom_{\SH^G_\triangleleft(X)}(\Sigma^{a,b} \Sigma^{\sL-\sO_X} \mathbf{1}_X,  f^! \EM_{G,Y}(\sW_*))
\]

Recalling that $\EM(\sW_*)$ is $\SL$-oriented, we only need to consider $G$-equivariant invertible sheaves for the twists, since for an arbitrary rank zero $v\in \mathrm{K}^G(X)$, the $\SL$-orientation induces the canonical isomorphisms
\begin{multline*}
\Hom_{\SH^G_\triangleleft(X)}(\mathbf{1}_X, \Sigma^{a,b} \Sigma^{v} \EM_{G,X}(\sW_*))\simeq
\Hom_{\SH^G_\triangleleft(X)}(\mathbf{1}_X, \Sigma^{a,b} \Sigma^{\det v} \EM_{G,X}(\sW_*))\\=
\EM(\sW_*)^{a,b}_G (X, \sL - \sO_X)
\end{multline*}
and
\begin{multline*}
\Hom_{\SH^G_\triangleleft(X)}(\Sigma^{a,b} \Sigma^{v}\mathbf{1}_X,  f^!\EM_{G,X}(\sW_*))\simeq
\Hom_{\SH^G_\triangleleft(X)}(\Sigma^{a,b} \Sigma^{\det v}\mathbf{1}_X,  f^!\EM_{G,X}(\sW_*))\\=
\EM(\sW_*)^{\BM,G}_{a,b} (X/Y, \sL-\sO_X),
\end{multline*}
where $\det v=[\sL-\sO_X]$. 

Noting that $\EM(\sW_*)$ is $\eta$-periodic, we have the canonical isomorphisms
\[
\EM(\sW_*)^{a,b}_G (X, \sL - \sO_X)\simeq \EM(\sW_*)^{a+m,b+m}_G (X, \sL - \sO_X)
\]
and
\[
\EM(\sW_*)^{\BM,G}_{a,b} (X/Y, \sL-\sO_X)\simeq\EM(\sW_*)^{\BM,G}_{a+m,b+m} (X/Y, \sL-\sO_X)
\]
for all $m\in\Z$. The $G$-equivariant $n$-th twisted Witt-sheaf cohomology group of $X$ is denoted by
\[
H^n_G(X, \sW(\sL)) := \EM(\sW_*)^{n,0}_G (X, \sE)\simeq \EM(\sW_*)^{n+m,m}_G (X, \sE);
\]
where $\sE := \sL - \sO_X$
and the $n$-the twisted Witt-sheaf Borel-Moore homology group of $X$ relative to $Y$ is denoted by
\[
H_n^{\BM,G}(X/Y, \sW(\sL)) := \EM(\sW_*)_{n,0}^{\BM,G} (X/Y, \sE)\simeq 
\EM(\sW_*)_{n+m,m}^{\BM,G} (X/Y, \sE).
\]
We set
\[
\Ccoh_G(X, \sW(\sL)):=\bigoplus_nH^n_G(X, \sW(\sL))
\]
and
\[
\Chom^{\BM,G}(X/Y, \sW(L)):=\bigoplus_nH_n^{\BM,G}(X/Y, \sW(\sL)).
\]

When $f$ is the structure morphism $p_X \colon X \to \Spec(k)$, we simply write
\[
\Chom^{\BM,G}(X, \sW(\sL))
\]
for $\Chom^{\BM,G}(X/k, \sW(\sL))$.
When $f: X \to X$ is the identity morphism, we have canonical identifications
\[
\Chom^{\BM,G}(X/X, \sW(\sL)) \simeq \Ccoh_G(X, \sW(\sL^{-1}))
\]
via (note the change in the grading)
\[
H_a^{\BM,G}(X/X, \sW(\sL)) \simeq H^{-a}_G(X, \sW(\sL^{-1})).
\]
More generally, for $f\colon X\to Y$ smooth of relative dimension $d$, the purity isomorphism $f^!\simeq \Sigma^{\Omega_{X/Y}}\circ f^*$ induces the Poincar\'e duality isomorphism
\begin{equation}\label{eqn:PD}
 \mathrm{H}_{d-\bullet}^{\BM,G}(X/Y, \sW(\sL))\overset{\text{P.D.}}{\simeq} \Ccoh_{G}(X, \sW(\sL^{-1}\otimes\omega_f)),
\end{equation}
an isomorphism of $\Ccoh(BG, \sW))$-modules.

Since $\EM(\sW_*)$ is a ring spectrum in $\SH^G_\triangleleft(k)$, that is, a commutative monoid object in the homotopy category, the multiplication on $\EM(\sW_*)$ induces products
\[
\EM(\sW_*)^{a,b}_G (X, \sL - \sO_X) \times \EM(\sW_*)^{a',b'}_G (X') \to \EM(\sW_*)^{a+a',b+b'}_G (X \times_k X', \sL);
\]
pulling back along the diagonal endows $\Ccoh_G(X, \sW)$ with the structure of a bi-graded associative ring with unit, and makes $\Ccoh_G(X, \sW(\sL))$ into a bi-graded $\Ccoh_G(X, \sW)$-module, as well as $H^0_G(X, \sW)$-module.

We also have a $\cap$-product pairing 
\begin{align*}
\cap: \EM(\sW_*)^{\BM,G}_{a,b} (X/Y, \sL - \sO_X) \times & \EM(\sW_*)^{c,d}_G (X, \sM - \sO_X) \\
& \to \EM(\sW_*)^{\BM,G}_{a-c,b-d} (X/Y, \sL \otimes \sM - \sO_X),
\end{align*}
for $G$-equivariant invertible sheaves $\sL, \sM$ on $X$.
This gives $\Chom^{\BM,G}(X, \sW(\sL))$ a bigraded $\Ccoh_G(X, \sW)$-module structure and in particular a $H^0_G(X, \sW)$-module. 

\subsection{Algebraic Borel construction}
Classically, equivariant cohomology and equivariant  Borel-Moore homology are defined
via algebraic analogues of the Borel construction.
We briefly recall the algebraic version of the Borel construction due to \cite{Morel-Voevodsky}, and compare it with the definitions given above following \cite{KR-lisse}.

Suppose $G$ is a closed subgroup scheme of $\GL_n$ over $B = \Spec(k)$ for some $n$. Let $E_m \GL_n$ denote the $B$-scheme of $(n+m)\times n$ matrices of rank $n$, equipped with the action of $\GL_n$ by left multiplication.
We write $E_m G$ for the scheme $E_m \GL_n$ endowed with the induced $G$-action obtained by restriction along the given fixed embedding
$G \hookrightarrow \GL_n$ over $B$.
There is a natural $G$-equivariant embedding $E_m G \hookrightarrow E_{m+1} G$, given by inserting a zero column in the $(m+1)$-th position.
The $\GL_n$-action on $E_m \GL_n$ is free, and hence the $G$-action on $E_m G$ is also free.
We denote the quotient $B_m G := E_m G/ G$ with induced embedding $B_m G\hookrightarrow B_{m+1}G$ and the resulting colimit gives us the algebraic construction of the Borel approximation
\[
B_\triangleleft G := \underset{m}{\colim} ~ B_m G.
\]
One can consider $B_m G$ as the fppf quotient sheaf or as an algebraic space, but in fact $B_m G$ is represented by a smooth quasi-projective $k$-scheme; this follows from   \cite[Proposition 7.17, Theorem 7.18 and its
proof]{Milne}. More generally, for $X$ a finite-type $k$-scheme with $G$-action, the fppf quotient 
$X \times^G E_m G:=(X \times_k E_m G)/G$ is similarly represented by a finite-type $k$-scheme, which is smooth, resp. quasi-projective, over $k$ if $X$ is. 

Given a smooth $k$-scheme $X$ with $G$-action, by \cite[Cor.~6.3,~6.4]{KR-lisse} and the boundedness of $\EM(\sW_*)$, there are canonical isomorphisms:
\begin{equation} \label{Defn:Witt}
\begin{aligned}
H^n_G(X, \sW(\sL))[p^{-1}] & \simeq \lim_m H^n(X \times^G E_m G, \sW(\sL))[p^{-1}], \\
H_n^{\BM,G}(X, \sW(\sL))[p^{-1}] & \simeq \lim_m H_n^{\BM}(X \times^G E_m G, \sW(\sL))[p^{-1}],
\end{aligned}   
\end{equation}
after inverting the exponential characteristic $p$ of the field $k$; if $k$ is perfect, one has these isomorphisms without inverting $p$. Moreover, for fixed degree $n$, the inverse system defining the respective limit is eventually constant. The localization triangle for Borel-Moore homology extends \eqref{Defn:Witt} to the case of a finite-type algebraic space $X$ over $k$; again, the inverse system is eventually constant for fixed degree.  

The right-hand side of \eqref{Defn:Witt} gives the classical definition of Borel equivariant cohomology and Borel-Moore homology of $X$ as the ordinary cohomology and Borel--Moore homology of the Borel construction of $X$.
In particular, when $X = \Spec k$, we obtain
\[
\Ccoh_G(\Spec k, \sW(\sL))[p^{-1}] \simeq \lim_m \Ccoh(B_m G, \sW(\sL))[p^{-1}].
\]
We sometimes write $\Ccoh(BG, \sW(\sL))$ for $\Ccoh_G(\Spec k, \sW(\sL))$.

\begin{rem} Suppose we have resolution of singularities for finite-type $k$-schemes, i.e., $k$ has characteristic zero. Using the fact that a motivic spectrum satisfies cdh descent \cite[Prop. 3.7]{Cisinski-cdh}, one can show that for $p:X\to \Spec k$ a finite-type $k$-scheme, $p^*\EM(\sW_*)\in\SH(X)$ is $n$-co-connective for some finite $n$, and then one can apply \cite[Cor.~6.3,~6.4]{KR-lisse} to recover \eqref{Defn:Witt} for $H^n_G(X, \sW(\sL))$, along with the fact that the inverse system $H^n(X \times^G E_m G, \sW(\sL))$ is eventually constant for fixed $n$. In the sequel, we will only use \eqref{Defn:Witt} for $\Chom^{\BM,G}(-,-)$, so this remark is inserted here only for the sake of completeness.
\end{rem}

\subsection{Functorialities and properties} In \cite{DJK}, it is shown how the six-functor formalism on $\SH(-)$ for schemes gives rise to a collection of functorialities for cohomology and Borel-Moore-homology, and their associated cup and cap products. These constructions and properties have been extended to derived algebraic stacks in \cite{Khan-Intersection}, and via \eqref{Defn:Witt}, these  extend without change to give the corresponding collection of functorialities in the $G$-equivariant setting for derived algebraic stacks. The only possible exception is the localization triangle, but in our case the limit in \eqref{Defn:Witt} is degree-wise eventually constant, so taking the limit is an exact functor. It what follows, we give the references for the setting of derived algebraic stacks, which also yields the equivariant case. 

Let $S$ be a derived algebraic stack with $G$-action.
Let  $f: X \to Y$ be a $G$-equivariant morphism of derived algebraic stacks over $S$. Let $\sL$ be a $G$-equivariant invertible sheaf on $Y$.

If $f$ is proper, then there is a push-forward map \cite[\S 2.2.1]{Khan-Intersection}
\[
f_*: \Chom^{\BM,G}(X/S, \sW(f^*\sL)) \to \Chom^{\BM,G}(Y/S, \sW(\sL)),
\]
functorial for compositions of proper morphisms.

If $f: X \to Y$ is smooth, then $[f/G]:[X/G]\to [Y/G]$ is smooth,  and we have a pullback map \begin{equation}\label{eqn:smoothPB}
f^!: \Chom^{\BM,G}(Y/S, \sW(\sL)) \to \Chom^{\BM,G}(X/S, \sW(f^*\sL \otimes \omega_f)).
\end{equation}
$f^!$ is defined using homotopy purity $f^!\simeq \Sigma^{\Omega_f}\circ f^*$.

Let $\sE$ be a $G$-equivariant locally free sheaf on $Y$, or more generally a perfect complex of Tor-amplitude $\geq 0$.
Let $p \colon \V_Y(\sE) := \Spec(\Symm \sE) \to Y$ denote the smooth projection morphism.
Then, by \cite[Proposition 2.20]{Khan-Intersection}, $\A^1$-homotopy invariance holds, which asserts that the pullback map
\begin{equation} \label{eq:htpy-inv}
p^! \colon \Chom^{\BM,G}(Y/S, \sW(\sL)) \xrightarrow{\simeq}
\Chom^{\BM,G}(\V(\sE)/S, \sW(p^*(\sL \otimes \det(\sE))))
\end{equation}
is an isomorphism. Letting $0:Y\to \V(\sE)$ be the 0-section, define 
\begin{equation} \label{eq:0Gysin}
0^!\colon \Chom^{\BM,G}(\V(\sE)/S, \sW(p^*(\sL \otimes \det(\sE))))\to  \Chom^{\BM,G}(Y/S, \sW(\sL))
\end{equation}
to be the inverse of $p^!$.

Recall that a morphism $f:X\to Y$ of derived stacks over a derived stack $S$ is {\em quasi-smooth} if the cotangent complex $L_f$ is perfect of Tor-amplitude $[-1,0]$; we say $X$ is quasi-smooth if the structure map $X\to S$ is quasi-smooth. The pullback for smooth morphisms extends to {\em Gysin pullback maps} for quasi-smooth morphisms, using the {\em specialization map}.

Gysin pullback for a regular closed immersion $i$ of classical schemes is constructed using the specialization to the normal cone map associated to $i$ (see, for e.g., \cite[Defn.~3.2.4]{DJK}).
The construction of the specialization map is extended to all quasi-smooth morphisms of derived algebraic stacks in   \cite[Construction 3.4, Theorem 3.12, Theorem 3.13]{Khan-Intersection}, using a derived version of the deformation-to-the-normal-cone construction \cite[Thm.~1.3]{Khan-Intersection}. 

Let $f \colon X \to Y$ be a $G$-equivariant morphism of finite type between derived algebraic stacks over a derived algebraic stack $S$ with $G$-action.
Let $L_f$ denote the relative cotangent complex,  let $\sN_f := L_f[-1]$ denote the shifted cotangent complex. 
Let $p \colon N_f := \V(\sN_f) \to X$ denote the derived vector bundle stack over $X$ associated to $\sN_f$, and set $q := f \circ p$.
For any $G$-equivariant invertible sheaf $\sL$ on $Y$, the specialization map is  a morphism
\[
sp_f: \Chom^{\BM,G}(Y/S, \sW(\sL)) \rightarrow
\Chom^{\BM,G}(N_f/S, \sW(q^* \sL)).
\]

\begin{defn}\label{def:QSGysin}
Suppose that $f : X \to Y$ is quasi-smooth.
The Gysin pullback \cite[Construction 3.4]{Khan-Intersection}
\[
f^! \colon \Chom^{\BM,G}(Y/S, \sW(\sL)) \to
\Chom^{\BM,G}(X/S, \sW(f^*\sL \otimes \det L_f))
\]
is defined as the composite
\begin{align*}
\Chom^{\BM,G}(Y/S, \sW(\sL))
& \xrightarrow{\sp_f}
\Chom^{\BM,G}(N_f/S, \sW(q^* \sL)) \\
& \xrightarrow{0^!}
\Chom^{\BM,G}(X/S, \sW(f^*\sL \otimes (\det \sN_f)^{-1})) \\
& = \Chom^{\BM,G}(X/S, \sW(f^*\sL \otimes \det L_f)),
\end{align*}
where the first map $\sp_f$ is the specialization map. Note that the pullback map $0^!$ \eqref{eq:0Gysin}  has already been defined without the use of the specialization map, as $\sN_f$ has Tor-amplitute $\ge0$. 
\end{defn}

The Gysin maps  agree with the pullback maps \eqref{eqn:smoothPB} for smooth $f$ and  are functorial for compositions of quasi-smooth morphisms; this latter follows from the functoriality of fundamental classes \cite[Theorem 3.12]{Khan-Intersection}. Gysin/smooth pullback maps also satisfy a (quasi-)smooth/proper base change formula for homotopy cartesian squares. This is \cite[\S 2.2.2]{Khan-Intersection} for the smooth case and  \cite[Construction 3.4, Theorem 3.12, Theorem 3.13]{Khan-Intersection}  for the quasi-smooth case.   
 
For any $G$-equivariant closed substack $i: Z \hookrightarrow Y$ with open complement $j: U := Y \setminus Z \hookrightarrow X$, there is a  long exact localization sequence \cite[Theorem 2.18]{Khan-Intersection}:
\begin{multline*}
\cdots \xrightarrow{\partial} \EM(\sW_*)^{\BM,G}_{a,b} (Z/S, i^*\sE) \xrightarrow{i_*} \EM(\sW_*)^{\BM,G}_{a,b} (Y/S, \sE) \\ \xrightarrow{j^!} \EM(\sW_*)^{\BM,G}_{a,b} (U/S, j^* \sE)
     \xrightarrow{\partial} \EM(\sW_*)^{\BM,G}_{a+1,b} (Z/S, i^* \sE) \to\cdots,
\end{multline*}
where $\sE := \sL - \sO_Y$.

In particular we have the derived invariance and nil-invariance property 
\[
\Chom^{\BM,G}(Y_\red/S, \sW(\sL)) \simeq \Chom^{\BM,G}(Y_\cl/S, \sW(\sL)) \simeq \Chom^{\BM,G}(Y/S, \sW(\sL)),
\]
where $Y_\cl$ denotes the classical truncation of $Y$ and $Y_\red:=(Y_\cl)_\red$ its reduction.

\begin{rem}  Let $\sE$ be a perfect complex of Tor-amplitude $\ge0$ on a derived stack $Y$,  giving the vector bundle $p:\V_Y(\sE) := \Spec(\Symm \sE)\to Y$ with  0-section $0:Y\to \V_Y(\sE) := \Spec(\Symm \sE)$. 
We have already defined the pull-back map $0^!$ \eqref{eq:0Gysin} as the inverse of $p^!$, which is an isomorphism by \cite[Proposition 2.20]{Khan-Intersection}. The functoriality of the Gysin pullback tells us that the two definitions of $0^!$ agree.
\end{rem}

\begin{defn}
    Let $\sE$ be a $G$-equivariant locally free sheaf of rank $r$ on a derived algebraic stack $X$ with $G$-action. Write $p: E = \V_X(\mathcal{E}) \to X$ for the total space of the associated vector bundle $E:= \V(\sE) = \Spec(\Symm(\sE))$ and $0: X \to E$ for the zero section. The \emph{$G$-equivariant Euler class} $e^G(\sE) \in H^r_G(X, \sW(\det \sE))$ is defined as the image of $1 \in H^0_G(X, \sW)$ under the composite:
    \begin{align*}
    H^0_G(X, \mathcal{W})&=
    H_0^{\BM,G}(X/X, \mathcal{W})\\&\xrightarrow{0_*} H_0^{\BM,G}(E/X, \mathcal{W})\\&\xrightarrow{0^!} 
    H_{-r}^{\BM,G}(X/X, \sW((\det \sE)^{-1}))\\&=
    H^r_G(X, \sW(\det \sE)).
    \end{align*}    
\end{defn}

\begin{rem}\label{rem:0!0*} 
1. By the excess intersection formula \cite[Proposition 3.15]{Khan-Intersection}, $0^!0_* = -\cap e^G(\sE)$. Since $p^!$ is invertible with inverse  $0^!$,  we get
\begin{equation} \label{eq:excess}
  0_* = p^!0^!0_*= p^!(- \cap e^G(\sE)).  
\end{equation}
2. One can also define $e^G(\sE)$ using Poincar\'e duality \eqref{eqn:PD} for the smooth morphism $E\to X$, defined as the image of $1 \in H^0_G(X, \sW)$ under the composite:
   \begin{align*}
    H^0_G(X, \mathcal{W})&=
    H_0^{\BM,G}(X/X, \mathcal{W})\\&\xrightarrow{0_*} H_0^{\BM,G}(E/X, \mathcal{W})\\&\xymatrix{\ar[r]^{\text{PD}}_\sim&}H^r_G(E, \mathcal{W}(\det\sE))\\
& \xrightarrow{0^*}     H^r_G(X, \sW(\det \sE)).
    \end{align*}    

\end{rem}

\subsection{Witt cohomology of $BN^n$}
Our main group scheme of interest will be $G = N^n$, where $N$ is the normalizer of the diagonal torus $T \simeq \G_m$ in $\SL_2$.
The group scheme $N$ is the closed subgroup scheme of $\SL_2$ generated by
\[
T := \Bigl\{ \begin{pmatrix}
t & 0 \\
0 & t^{-1}
\end{pmatrix} \Bigr\}
\subseteq \SL_2
\qquad \text{and} \qquad
\sigma := \begin{pmatrix}
0 & 1 \\
-1 & 0
\end{pmatrix}.
\]

The inclusions $\iota:N\hookrightarrow \SL_2\hookrightarrow\GL_2$ gives us the rank two representation $\rho_1:N\to \GL_2$ with canonically trivialized determinant. This in turn gives us the rank two locally free sheaf $\tilde{O}(1)$ on $BN$ with canonical trivialization of  $\det \tilde{O}(1)$. We let $e\in H^2(BN, \sW)$ denote the $N$-equivariant Euler class $e^N(\tilde{O}(1))$. The  character $\rho_0^-:N\to \{\pm1\}$ with $\rho_0^-(T)=\{1\}$, $\rho_0^-(\sigma)=-1$ defines the invertible sheaf $\gamma$ on $BN$, which is a generator of $\Pic(BN)\simeq \Z/2$. The triviality of the character $(\rho_0^-)^{\otimes 2}$  gives us an isomorphism $\phi:\gamma\otimes_{\sO_{BN}}\gamma\xrightarrow{\sim}\sO_{BN}$, which defines a quadratic form $Q:\gamma\to \sO_{BN}$ on $BN$, $Q(s):=\phi(s\otimes s)$, inducing the global section $q\in H^0(BN, \sW)$.

We have the following description of the cohomology rings  $H^*(BN, \sW)$ and $H^*(BN^n, \sW)$, and some localizations.

\begin{prop}[\hbox{\cite{Levine}}] \label{prop:BNCoh} Let $W(k)[x,y]$ be the graded polynomial algebra over $W(k)$ with generators $x$ of degree 0 and $y$ of degree 2. Sending $x$ to $q\in H^0(BN, \sW)$ and $y$ to $e\in H^2(BN, \sW)$ gives an isomorphism
\[
W(k)[x,y]/(x^2-1, (x+1)y)\to H^*(BN, \sW)
\]
In particular, $H^*(BN, \sW)=W(k)[e]\oplus W(k)\cdot q$ as $W(k)$-module, with $W(k)\cdot q$ the free graded $W(k)$-module with generator $q$ and $W(k)[e]$ the graded polynomial algebra over $W(k)$ with generator $e$. \\[2pt]
2. The localization $H^*(BN, \sW)[1/e]$ is isomorphic to $W(k)[e, 1/e]$, with $q$ mapping to $-1$.\\[2pt]
3.  Let $n\ge1$ be an integer, let $\pi_j:BN^n=(BN)^n\to BN$ be the $j$th projection and let $e_j:=\pi_j^*(e)$. Then the external product $H^*(BN, \sW)^n\to H^*(BN^n, \sW)$ induces an isomorphism of  $W(k)$-algebras
\[
H^*(BN, \sW)^{\otimes_{W(k)} n} \simeq H^*(BN^n, \sW).
\]
In particular, $H^*(BN^n, \sW)$ contains the $W(k)$-subalgebra $W(k)[e_1,\ldots, e_n]$, and we have the isomorphism
\[
H^*(BN^n, \sW)[1/\prod_{i=1}^n e_i]\simeq W(k)[e_1^{\pm 1},\ldots, e_n^{\pm 1}].
\]
\end{prop}

\begin{proof} (1) follows from the computation of $H^*(BN, \sW)\times H^*(BN, \sW(\gamma))$ in \cite[Theorem 9.61]{Levine}, (2) is \cite[Corollary 9.62]{Levine} and (3) is \cite[Corollary 9.63]{Levine}.
\end{proof}

\begin{rem}\label{rem:Polynomial} Via Proposition~\ref{prop:BNCoh}(3), the unit map $\Z\to W(k)$ gives the canonical ring homomorphism of the $\Z^n$-graded polynomial ring  $\Z[e_1,\ldots, e_n]$ to $H^*(BN^n, \sW)$.
\end{rem}

\subsection{G-stabilizers}
Let $X$ be an algebraic stack over $B = \Spec(k)$ with $G$-action, let $\sX:=[X/G]$ with quotient map $\pi:X\to \sX$. We have an induced map $\sX \to BG$.
For any scheme $A$ and every $A$-valued point $x$ of $X$, we have an induced exact sequence of group algebraic spaces over $A$:
\[
1 \to \underline{Aut}_{\sX/BG}(\pi(x)) \to \underline{Aut}_{\sX}(\pi(x)) \to G_A,
\]
where $\underline{Aut}_{\sX}(\pi(x))$(resp. $\underline{Aut}_{\sX/BG}(\pi(x))$) denotes the base change of the inertia stack $I_{\sX} \to \sX$ (resp. the relative inertia stack $I_{\sX/BG} \to \sX$) to the point $\pi(x)$.
From the cartesian diagram:
\[
\begin{tikzcd}
    X \ar{r} \ar{d} & B \ar{d} \\
    \sX \ar{r} & BG,    
  \end{tikzcd}
\]
we see moreover that we have a natural isomorphism $\underline{Aut}_X(x) = \underline{Aut}_{X/B}(x) \xrightarrow{\simeq} \underline{Aut}_{\sX/BG}(\pi(x)),$ where the first equality holds since $B$ is a scheme.

\begin{defn}
The \emph{$G$-stabilizer} (or \emph{stabilizer of the $G$-action}) at $x$ is the fppf sheaf of groups on $A$, $\St^G_X(x)$, defined as the cokernel of the homomorphism 
\[
\underline{Aut}_{\sX/BG}(\pi(x)) \hookrightarrow \underline{Aut}_\sX(\pi(x)),
\]
and is therefore a subgroup of $G_A$.
      By the identification above, we have a short exact sequence
      \begin{equation}\label{eq:stabses}
        1 \to \underline{\Aut}_X(x) \to \underline{\Aut}_{\sX}(\pi(x)) \to \St^G_X(x) \to 1
      \end{equation}
      of sheaves of groups over $A$.
\end{defn}

\begin{rem}\label{StabilizerProperties}
If $x$ is a field-valued point of $X$, $A=\Spec F$ for some field $F$, then $\St^G_X(x)$ is a subgroup scheme of the group-scheme $G_F$ over $F$, see \cite[Remark 1.6]{constack}.  Note also, that if $x$ is a geometric point of $X$, i.e., $A = \Spec(l)$ for an algebraically closed field $l$, $\St^G_X(x)$  is the subgroup scheme of $G_l$ with $l$-point the set of $g \in G_l(l)$ for which there exists an isomorphism $\alpha: x \to g \cdot x$ in $\underline{Aut}_X(x)$.    
\end{rem}

\section{Concentration theorem for Witt cohomology}\label{sec:Concentration}
\begin{prop} \label{prop:cohom-acyclicity}
  Let $X$ be a finite type algebraic space over $k$ with $N^n$-action. 
  Let $\sL$ be an $N^n$-equivariant invertible sheaf on $X$.
  Let $U \subseteq X$ be an $N^n$-stable quasi-compact open subspace such that for every geometric point $x \in U$, the $T^n$-stabilizers $St^{T^n}_x$  of the restricted torus action $T^n \subseteq N^n$ is a proper subgroup of $T^n$. 
  Then there is a non-empty $N^n$-stable open subscheme $V \subseteq U$ and a non-constant homogeneous polynomial $P \in \Z[e_1,\cdots, e_n]$ such that 
  \[
          \Ccoh_{N^n}(V, \sW(\sL|_V))[P^{-1}] = 0.
        \]
Here $P$ acts on    $\Ccoh_{N^n}(V, \sW(\sL|_V))$ via the ring homomorphism $\Z[e_1,\cdots, e_n]\to  \Ccoh(BN^n, \sW)$ of Remark~\ref{rem:Polynomial} combined with the  $\Ccoh(BN^n, \sW)$-module structure on $\Ccoh_{N^n}(V, \sW(\sL|_V))$ induced by the structure morphism $V\to \Spec k$. 
  \end{prop}

\begin{proof} 
Without loss of generality, by further inverting the exponential characteristic of $k$ if necessary, we may assume that the field $k$ is perfect. Indeed this follows from \cite[Cor.~2.1.9~(ii)]{Elmanto-Khan}  in view of \eqref{Defn:Witt}.

Since $\Ccoh_{N^n}(-,\sW(L))$ is nil-invariant, we have $\Ccoh_{N^n}(Y,\sW(L))$= $\Ccoh_{N^n}(Y_\red,\sW(L))$ for any open subspace $Y$ of $X$. 
We may therefore assume that $X$ is reduced.  
Also we may replace $X$ with $U$ and assume that for every geometric point $x \in X$, the $T^n$-stabilizer $St^{T^n}_x$ of the restricted torus action $T^n \subset N^n$ is a proper subgroup of $T^n$. 

By \cite[Prop.~6.6, Prop.~6.7]{Knutson}, there is a dense open subspace $W$ of $X$ such that a point $x\in X$ is in $W$ if and only if $x$ admits an affine neighborhood in $W$. In particular, $W$ is an open subscheme of $X$, and since $X$ is of finite type over $k$, so is $W$. Moreover, as the property defining the points of $W$ is characteristic, $W$ is an $N^n$-stable subspace of $X$, so we have the induced $N^n$-action on $W$. Thus, we may assume that $X$ is a reduced, finite type $k$-scheme. 

In particular, as an algebraic space, $X$ is locally separated, hence we may apply \cite[Lem.~4.3]{Thomason} to find a dense $N^n$-stable open subscheme $W$ of $X$ that is separated. Replacing $X$ with $W$, we may assume that $X$ is a reduced, separated scheme of finite type over $k$. 

We now consider the restriction of the $N^n$-action to the torus $T^n\subset N^n$. By \cite[Lem.~4.8]{Thomason}, $X$ admits a $T^n$-stable non-empty affine open subscheme $W$; it follows from the proof of {\it loc.\! cit.} that we may assume that $W$ is irreducible, hence integral. 

Let $\overline{W}\subset X$ be the closure of $W$, a $T^n$-stable integral component of $X$. The quotient $N^n/T^n\simeq (\Z/2)^n$ acts on the set of $N^n$-translates of $\overline{W}$, considered as a subset of the set of integral components of $X$. Similarly, we have the $(\Z/2)^n$-action on the set of $N^n$-translates of $W$. Let $H\subset (\Z/2)^n$ be the stabilizer of the component $\overline{W}$. Note that  $\cap_{h\in H}h\cdot W$ is a dense open subset of $\overline{W}$, since $\overline{W}$ is irreducible, and is affine, since $X$ is separated. Replacing $W$ with $\cap_{h\in H}h\cdot W$ and changing notation,  the quotient group  $(\Z/2)^n/H$ acts on the set of $N^n$-translates of $W$. Moreover, for $g\neq g'\in (\Z/2)^n/H$, $g\overline{W}$ and $g'\overline{W}$ are distinct integral components of $X$, so the open subset  $gW\cap g'W$ of $g\overline{W}$ is contained in the proper closed subset $g\overline{W}\cap g'\overline{W}$ of $g\overline{W}$, hence $gW\cap g'W=\0$.
Letting $V=\amalg_{g\in (\Z/2)^n/H}g\cdot W$,  $V$ is thus a non-empty $N^n$-stable affine open subset of $X$.  

By \cite[Proposition 9.11]{Levine}, after replacing $V$ with a suitable $N^n$-stable dense open subscheme, we may assume  the $N^n$-quotient $p:V \to Z$ exists, with $Z$ quasi-projective over $k$; in addition, since $N^n$ is smooth over $k$, we may take $V$ so that the quotient map $p$ is a smooth morphism. Since $V$ is reduced, $Z$ is also reduced and since $k$ is perfect, $Z$ admits a dense open subscheme $Z_0$, smooth over $k$. Replacing $V$ with $p^{-1}(Z_0)$, we may assume that $V$ is smooth and equi-dimensional of dimension $d$ over $k$.
 Note that since $V$ has no geometric points with $St^{T^n}_x = T^n_x$, $V^{T^n} = \emptyset$.
 
Since $V$ is smooth of dimension $d$ over $k$, we have the Poincar\'e duality isomorphism \eqref{eqn:PD} (as modules over $\Ccoh(BN, \sW)$)
 \[
\Ccoh_{N^n}(V,\sW(\sL))\simeq \mathrm{H}_{d-\bullet}^{\BM, N^n}(V, \sW(\sL\otimes \omega_{V/k}^{-1})).
\]
By \cite[Proposition 9.81]{Levine}, there is a non-zero $P\in \Z[e_1,\ldots, e_n]$, homogeneous of strictly positive degree, such that 
\[
\mathrm{H}_{d-\bullet}^{\BM, N^n}(V, \sW(\sL\otimes \omega_{W/k}^{-1}))[P^{-1}]=0,
\]
and hence 
\[
\Ccoh_{N^n}(V,\sW(\sL))[P^{-1}]=0
\]
as well. 

\end{proof}

\begin{thm}[Witt Concentration] \label{thm:Witt-concentration}
 Let $X$ be an algebraic stack over $k$ with $N^n$-action. 
  Let $\sL$ be a $N^n$-equivariant invertible sheaf on $X$.
  Let $i: Z \hookrightarrow X$ be an $N^n$-invariant closed substack such that for every geometric point $x \in X \setminus Z$, the $T^n$-stabilizers $St^{T^n}_x$  of the restricted torus action $T^n \subseteq N^n$  is a proper subgroup of $T^n$. 
  Then there is a non-constant homogeneous polynomial $P \in \Z[e_1,\cdots, e_n]$ such that the pushforward map
  \[
          i_*: \Chom^{\BM,N^n}(Z, \sW(i^* \sL)) \to \Chom^{\BM,N^n}(X, \sW(\sL))
        \]
   induces an isomorphism after inverting $P$.

   \end{thm}

   \begin{proof}

   Using the localization triangle
   \[
          \Chom^{\BM,N^n}(Z, \sW(i^* \sL)) \xrightarrow{i_*} \Chom^{\BM,N^n}(X, \sW(\sL)) 
          \xrightarrow{j^*} \Chom^{\BM,N^n}(X \setminus Z, \sW(\sL)),
        \]
   the theorem is equivalent to proving that 
   \begin{equation} \label{eq:Wittloc}
   \Chom^{\BM,N^n}(X \setminus Z, \sW(\sL))[1/P] = 0
   \end{equation}
   for some non-constant homogeneous polynomial $P \in \Z[e_1,\cdots, e_n]$.
   Therefore by replacing $X$ with $X \setminus Z$ we may assume that for every geometric point $x$ in $X$, $St^{T^n}_x \neq T^n_x$ and show that $\Chom^{\BM,N^n}(X, \sW(\sL))[1/P] = 0$.
   By nil-invariance we can further assume that $X$ is reduced.
   By noetherian induction and again using the localization sequence it is enough to show that there exists an $N^n$-equivariant open substack for which \eqref{eq:Wittloc} holds.

    Let $I_X$ denote the inertia stack of $X$. $I_X$ has a natural $N^n$-action such that the map $I_X \to X$ is $N^n$-equivariant. Consider the morphism $[I_X/N^n] \to [X/N^n]$. Since $X$ is reduced and quasi-compact, there exists a non-empty open substack $\sY$ of $[X/N^n]$ such that  $[I_X/N^n] \to [X/N^n]$ is flat over $\sY$. Indeed, take a smooth cover $S\to[X/N^n]$ by an algebraic space $S$, and a smooth cover $S'\to S\times_{[X/N^n]}[I_X/N^n]$. By generic flatness for   morphisms of algebraic spaces   \cite[Tag~06QT]{Stacks} there is a dense open subspace $W\subset S$ for which $S'\times_SW\to W$ is flat. As $W\to [X/N^n]$ is smooth, this map has open image $\sY$ in   $[X/N^n]$, which has the desired property.   Let $Y=X\times_{[X/N^n]}\sY\subset X$ be the pullback of $\sY$. Then $Y$ is an $N^n$-stable open substack of $X$ and $I_Y\to Y$ is the pullback of $[I_X/N^n] \to [X/N^n]$ under $Y\to \sY\to  [X/N^n]$. By base-change,  $I_Y$ is flat over $Y$, so by \cite[Tag~06QJ]{Stacks}, $Y$ is a gerbe over an algebraic space $M$, with respect to a flat finitely presented group algebraic space, and as an open substack of $X$, $Y$ is finitely presented over $k$ with separated diagonal.

    Note also that $M$ is locally of finite type over $k$, since $Y$ is fppf locally a trivial gerbe over $M$. Since $Y$ is of finite presentation over $k$,  $Y$ is quasi-compact and thus $M$ is also quasi-compact, hence of finite type over $k$. Replacing $X$ with $Y$ we may therefore assume that $X$ is a gerbe over an algebraic space $M$ of finite type over $k$.   Therefore, $X \to M$ is a coarse moduli space.

    The $N^n$-action on $X$ descends along $\pi : X \to M$ by \cite[Lem.~3.18]{LMB}.
    We claim that $\pi : X \to M$ is $T^n$-stabilizer-preserving, i.e., for every geometric point $x$ of $X$ the inclusion of subgroups $\St^{T^n}_X(x) \to \St^{T^n}_M(\pi(x))$ of $T^n_{k(x)}$ is surjective.
 To see this, a point of $\St^{T^n}_M(\pi(x))$ is a point $t$ of $T^n$ such that $t \cdot \pi(x) = \pi(x)$, so $\pi(t.x) = \pi(x)$ by $T^n$-equivariance of $\pi$.
    But this means precisely that there is an isomorphism $\alpha: x \xrightarrow{\simeq} t \cdot x$ as points of $X$, since for an algebraically closed field $l$, $\pi$ induces a bijection between equivalence classes of isomorphic $l$-points in $X$ and $l$-points in $M$. Therefore, $t \in \St^{T^n}_X(x)$.
    Furthermore, since $\pi$ is surjective \cite[Tag~06QI]{Stacks} it follows that for each geometric point of $M$, the $T^n$-stabilizer is a proper subgroup of $T^n$.
    Therefore by \propref{prop:cohom-acyclicity}, there exists a non-constant homogeneous polynomial $P \in \Z[e_1,\cdots, e_n]$ such that $P$ vanishes in $\Ccoh_{N^n}(V, \sW(\sL|_W))$ for some non-empty $N^n$-invariant open $V \subseteq M$. 

Let $U := V \times_M X$,  an $N^n$-invariant non-empty open substack of $X$. Since $\Chom^{\BM,N^n}(U, \sW(\sL|_U))$ is a module over $\Ccoh_{N^n}(V, \sW(\sL|_V))$,
    $\Chom^{\BM,N^n}(U, \sW(\sL|_U))[P^{-1}]$ vanishes as well.
    \end{proof}

\begin{defn}
    Let $\mathcal{F}$ be a $T$-equivariant coherent sheaf on an algebraic stack $X$ with $X$ having the  trivial action of a torus $T = \mathbb{G}_m$.
    Then we can decompose $\mathcal{F}$ into weight spaces
    \[
    \mathcal{F} = \bigoplus_{a \in \mathbb{Z}}{\mathcal{F}_a},
    \]
    where for each $t \in \G_m$, $a \in \mathbb{Z}$, $t$ acts on $\mathcal{F}$ by that character $\chi_a(t) = t^a$.
    
    The summand $\mathcal{F}^{\mathfrak{f}} := \mathcal{F}_0$ is called the \emph{fixed part} of $\mathcal{F}$ and the summand $\mathcal{F}^{\mathfrak{m}} :=   \oplus_{a \neq 0} \mathcal{F}_a$ is called the \emph{moving part}.

    If $X$ is algebraic stack with $N$-action such that the restricted $T$-action on $X$ is trivial, and $\sF$ is an $N$-equivariant coherent sheaf on $X$, then the $T$-fixed and $T$-moving parts, still denoted $\sF^\mathfrak{f}$ and $\sF^\mathfrak{m}$, respectively, are $N$-stable subsheaves of $\sF$. In fact, $\times\sigma:\sF\to \sigma^*\sF$ defines an isomorphism $\sF_a\to \sigma^*\sF_{-a}$, hence  $\sF^\mathfrak{f}=\sF_0$, $\sF^{\mathfrak{m}}=\oplus_{a\neq0}\sF_a$ are   $N$-stable.
    
    Further, if $\mathcal{F}$ is a locally free sheaf, then so are its fixed and moving parts.
\end{defn}

\begin{cor} \label{cor:conc.-0-section}
Let $X$ be a Deligne-Mumford stack with $N$-action such that the restricted action of the  torus $T$ on $X$ is trivial. 
Let $\mathcal{L}$ be an $N$-equivariant invertible sheaf on $X$.
Let $\mathcal{F}$ be an $N$-equivariant coherent sheaf on $X$, such that  the fixed part of $\mathcal{F}$ for the restricted $T$-action is the 0-subsheaf.  Write $p: F = \V_X(\mathcal{F}) \to X$ for the total space of the associated affine cone.

\begin{enumerate}
\item There is a non-constant homogeneous polynomial $P_{\mathcal{F}} \in \mathbb{Z}[e]$ such that  the pushforward along the zero section $0 : X \to F$ induces an isomorphism 
      \begin{equation*}
        0_* : \Chom^{\BM,N}(X, \mathcal{W}(\mathcal{L}))[P_{\mathcal{F}}^{-1}]
        \to \Chom^{\BM,N}(F, \mathcal{W}(p^*\mathcal{L}))[P_{\mathcal{F}}^{-1}].
      \end{equation*}
\item There is a finite stratification of $U:=F\setminus 0(X)$ by $N$-stable closed substacks
 \[
 \0=U_{-1}\subset U_0\subset\ldots\subset U_N=U
 \]
 \end{enumerate}
 such that, letting $U^0_i=U_i\setminus U_{i-1}$, there is a non-constant homogeneous polynomial $P_i\in \mathbb{Z}[e]$ such that $\Ccoh_N(U_i^0, \sW(\sL|_{U_i}))[P_i^{-1}]=0$.
\end{cor}

\begin{proof} Let $U\subset F$ be the complement of the 0-section, with projection $p_U:U\to X$. Since $\underline{Aut}_X(x)$ is unramified and therefore, zero-dimensional at any field valued point $x$ of $X$, it follows from \cite[Prop.~4.8]{constack} that for all geometric points in $U$, the $T$-stabilizers are proper subgroups of $T$. Applying  \eqref{eq:Wittloc} with $F$ replacing $X$ shows that there is a   non-constant homogeneous polynomial $P_{\mathcal{F}} \in \mathbb{Z}[e]$ such that
$\Chom^{\BM,N}(U, \mathcal{W}(p_U^*\mathcal{L}))[P_{\mathcal{F}}^{-1}]=0$. Then the localization sequence shows that $0_* : \Chom^{\BM,N}(X, \mathcal{W}(\mathcal{L}))[P_{\mathcal{F}}^{-1}]\to \Chom^{\BM,N}(F, \mathcal{W}(p^*\mathcal{L}))[P_{\mathcal{F}}^{-1}]$ is an isomorphism. this proves (1).
        
For (2), using noetherian induction, it suffices to find a non-empty open substack $U^0\subset U$ and a non-constant homogeneous polynomial $P\in \mathbb{Z}[e]$  such that  $\Ccoh_N(U^0, \sW(\sL|_{U^0}))[P^{-1}]=0$.  As above, the $T$-stabilizers are proper subgroups of $T$ for all geometric points in $F\setminus 0(X)$.  Arguing as in the proof of \thmref{thm:Witt-concentration}, there is a non-empty $N$-stable open substack $U'$ of $U$ that is a gerbe over an algebraic space $M$ of finite type over $k$, with respect to a flat finitely presented group algebraic space.  In addition, $\pi\colon U'\to M$ is a coarse moduli space, the $N$-action on $U'$ descends along $\pi$ to an $N$-action on $M$, and for each geometric point $x$ of $M$, 
$\St^{T}_M(x)$ is a proper subgroup scheme of $T$.   By \propref{prop:cohom-acyclicity}, there exists a non-constant homogeneous polynomial $P \in \Z[e]$ and an $N$-stable non-empty open subscheme $W$ of $M$ such that $P$ vanishes in $\Ccoh_{N}(W, \sW)$. Letting $U^0:=\pi^{-1}(W)$, $\Ccoh_{N}(U^0, \sW(\sL|_{U^0}))$ is a module for $\Ccoh_{N}(W, \sW)$, hence 
$\Ccoh_{N}(U^0, \sW(\sL|_{U^0}))[P^{-1}]=0$.     
\end{proof}

\section{Localized Euler class and Gysin pull-backs}\label{sec:LocEuler}

\subsection{Localized Euler classes}

\begin{prop} \label{prop:euler-class-inv.}
Let $X$ be a Deligne-Mumford stack with $N$-action, such that the action of the restricted torus $T$ on $X$ is trivial. 
Let $\mathcal{L}$ be an $N$-equivariant invertible sheaf on $X$.
Let $\mathcal{E}$ be an $N$-equivariant locally free sheaf on $X$, such that  the fixed part of $\mathcal{E}$ for the restricted $T$-action is the 0-subsheaf, and let  $P_{\mathcal{E}} \in \mathbb{Z}[e]$ be the non-constant homogeneous polynomial given by Corollary~\ref{cor:conc.-0-section} for $\sF=\sE$. Then the $N$-equivariant Euler class $e^N(\sE)$ is invertible in $\Ccoh_N(X, \sW(\det \sE))[1/P_{\sE}]$. More precisely, there is an element $e^N(\sE)^{-1}\in \Ccoh_N(X, \sW(\det^{-1} \sE))[1/P_{\sE}]$ with
\[
e^N(\sE)^{-1}\cup e^N(\sE)=1
\]
under the cup product pairing 
\[
\Ccoh_N(X, \sW(\det^{-1}\sE))[1/P_{\sE}]\times \Ccoh_N(X, \sW(\det \sE))[1/P_{\sE}]\to 
\Ccoh_N(X, \sW)[1/P_{\sE}].
\]
Moreover, we also have $e^N(\sE)\cup e^N(\sE)^{-1}=1$.
\end{prop}

\begin{proof}
    By $\mathbb{A}^1$-homotopy invariance, $0^!$ is an isomorphism. Since $\sE$ has no fixed part for the $T$-action, for $E = \V_X(\mathcal{E})$, $E^T$ is the 0-section.  Thus, by \corref{cor:conc.-0-section}, $0_*$ is an isomorphism after inverting $P_\sE$, hence $0^!0_*$ is an isomorphism after inverting $P_\sE$.
    
By Remark~\ref{rem:0!0*}, for an $N$-equivariant invertible sheaf $\sL$ on $X$,  the composition $0^!0_*:\Ccoh_N(X, \sW(\sL))\to \Ccoh_N(X, \sW(\sL\otimes\det \sE))
$ is cup product with $e^N(\sE)$. Taking $\sL=\det^{-1}\sE$, the $\otimes$-inverse of $\det\sE$,  the map
\[
0^!0_*=(-)\cup e^N(\sE):\Ccoh_N(X, \sW(\det^{-1}\sE))[1/P_{\sE}]\to \Ccoh_N(X, \sW)[1/P_{\sE}]
\]
is an isomorphism, giving us the element $e^N(\sE)^{-1}$ mapping to 1. 

The last assertion follows from the fact that products in $H^{2*}(-,\sW(-))$ are commutative.  
\end{proof}

We extend the definition of the $N$-equivariant Euler class of a locally free sheaf to the case of a  perfect complex $\sE$ of Tor-amplitude $[-1,0]$ on a derived Deligne-Mumford stack $X$ with $N$-action, assuming that $T$ acts trivially on $X$ and that  the $T$-fixed part of $\sE$ is a locally free sheaf, i.e., concentrated in degree 0. This gives us as before an Euler class in the $N$-equivariant, twisted and localized Witt cohomology of $X$. In order to do this, we must first extend the classical homotopy invariance for vector bundles to the case of such perfect complexes, after a suitable localization. In what follows, for a $\Z[e]$-module $M$, we write $M_{\Q[e, e^{-1}]}$ for $M\otimes_{\Z[e]}\Q[e, e^{-1}]$.

\begin{thm}[Localized homotopy invariance] \label{thm:loc-htpy-inv}
Let $X \to S$ be an $N$-equivariant morphism of derived Deligne-Mumford stacks with $N$-action such that the action of the restricted torus $T$ on $X$ is trivial. 
Let $\mathcal{L}$ be an $N$-equivariant invertible sheaf on $X$.
Let $\mathcal{E} \in \Dperf^{N,[-1,0]}(X)$ be an $N$-equivariant perfect complex on $X$ of Tor-amplitude $[-1,0]$, such that the fixed part for the restricted $T$-action is concentrated in degree $0$, i.e., we have $\mathcal{E}^{\mathfrak{f}} \in \Dperf^{N,0}(X)$.
Then  the Gysin pullback along the quasi-smooth projection $p: E := \V_X(\mathcal{E}) \to X$
induces an isomorphism
\[
p^!: \Chom^{\BM,N}(X/S, \sW(\sL))_{\Q[e, e^{-1}]}\to \Chom^{\BM,N}(E/S, \sW(p^*(\sL \otimes \det(\sE))_{\Q[e, e^{-1}]}.
\]
\end{thm}

\begin{proof}  
By derived invariance \cite[Thm.~2.19]{Khan-Intersection}, we may assume that $X$ is classical and by  nil-invariance we may assume that $X$ is reduced. Let $x:\Spec l\to X$ be a geometric point and let $\pi(x):\Spec l\to [X/N]$ be the induced geometric point. 
Since $X$ is a Deligne-Mumford stack of finite type with quasi-compact, separated diagonal, $\underline{\Aut}_X(x)$ is a finite group, and by Remark~\ref{StabilizerProperties}, $\St^{N}_X(x)$ is a subgroup scheme of $N_l$, in particular, affine. From the exact sequence \eqref{eq:stabses}, we see that  $\underline{\Aut}_{[X/N]}(\pi(x))$ is an affine group-scheme over $l$. 
By  \cite[Prop.~3.5.9, Prop.~3.5.2]{Kresch}, we may stratify $[X/N]$ so that each of the finitely many strata is a global quotient stack of the form $[W/G]$, with $W$ a quasi-projective $k$-scheme and $G$ a smooth connected linear algebraic group acting linearly on $W$. This implies that $[W/G]$ has the resolution property by \cite[Lemma 2.5, Lemma 2.6]{ThomasonRes}. Using the localization sequence we reduce to the case of a global quotient stack $[W/G]$, hence we may assume that $[X/N]$ has the resolution property. 

Write $E^\mathfrak{m} = \V_X(\mathcal{E^\mathfrak{m}})$ and $E^\mathfrak{f} := \V_X(\mathcal{E^\mathfrak{f}})$
Then the map $p: E \to X$ factors as $E \to E^\mathfrak{m} \to X$, where $E \to E^\mathfrak{m}$ is a torsor under the vector bundle $E^\mathfrak{f}$. Therefore by homotopy invariance for vector bundle stacks \cite[Prop.~2.20]{Khan-Intersection}, we may replace $E$ by $E^\mathfrak{m}$ and assume that $E$ has no fixed part.

Using the resolution property, we may write $\sE = \text{cofib}(\sE^{-1} \xrightarrow{d} \sE^0)$, for some $N$-equivariant locally free sheaves $\sE^{-1}$, $\sE^0$, such that $\sE^{-1}$, $\sE^0$ have no fixed parts.
Let $0_{E^0}$, $0_{E^1}$, $0_E$ denote the zero-sections of $E^0, E^1$ and $E$, respectively, and let $p_{E^0}: E^0 \to X$ and $p_{E^1}: E^1 \to X$ denote the projection maps. By  \propref{prop:euler-class-inv.}, there is a non-zero homogeneous polynomial $P\in \Z[e]$ such that  the Euler classes $e^N(\sE^0)$ and $e^N(\sE^{-1})$ admits inverses $e^N(\sE^0)^{-1}$ and $e^N(\sE^{-1})^{-1}$  after inverting $P$.

We have the homotopy cartesian diagram in derived stacks
\[
\begin{tikzcd}
    E \ar{r}{f} \ar{d}{p} & E^0 \ar{d}{d} \\
    X \ar{r}{0_{E^1}} & E^1,
  \end{tikzcd}
\]
where $f$ and $d$ satisfy $0_{E^0} = f \circ 0_E$ and $p_{E^1} \circ d = p_{E^0}$. $X$, $E^0$ and $E^1$ are classical. Letting $\iota:E^\cl\hookrightarrow E$ denote the classical truncation of $E$, the closed immersion $\iota$ induces an isomorphism $\iota_*$ on $N$-equivariant Borel-Moore homology, using derived invariance again. Also $f^\cl:=f\circ\iota:E^\cl\to E^0$ is a closed immersion, with $f^\cl(E^\cl)=d^{-1}(0_{E^1})$. Let $j:U\to E^0$ denote the open complement $E^0\setminus f^\cl(E^\cl)$.

 In what follows, the maps are all defined on the relevant $N$-equivariant Borel-Moore homology groups, after applying $-\otimes_{\Z[e]}\Q[e,e^{-1}]$.  We have
\begin{align}\label{align:formual}
    f_*p^! & =^1 d^! 0_{E^1,*} \\
           & =^2 d^! (p_{E^1}^!(-) \cap e^N(\sE^{-1}))\notag \\
           & = p_{E^0}^! ( - \cap (e^N(\sE^0)^{-1} \cap e^N(\sE^{-1}))  \cap e^N(\sE^0))\notag\\
           &=^3 0_{E^0,*} (- \cap e^N(\sE^0)^{-1} \cap e^N(\sE^{-1}))\notag\\
           & = f_* 0_{E,*} (- \cap e^N(\sE^0)^{-1} \cap e^N(\sE^{-1})),\notag
\end{align}
where the first identity holds by base-change, $=^2$, $=^3$, hold by \eqref{eq:excess}. 

We claim that $f_*$ is an isomorphism.
Indeed, consider the $N$-invariant complements $U:= E^0 \setminus f^\cl(E^\cl)$, and $E^1 \setminus X$. By \corref{cor:conc.-0-section}, $E^1 \setminus X$ admits a finite filtration by reduced closed, $N$-invariant substacks 
\[
\0=V_{-1}\subset V_0\subset\ldots\subset V_N=E^1 \setminus X
\]
such that  
\[
\Ccoh_N(V_i\setminus V_{i-1}, \sW)_{\Q[e,e^{-1}]}=0
\]
for all $i=0,\ldots, N$. Since $f^\cl(E^\cl)=d^{-1}(0_{E^1})$, letting $U_i=d^{-1}(V_i)$ gives the filtration of $U$
\[
\0=U_{-1}\subset U_0\subset\ldots\subset U_N=U.
\]
As $\Chom^{\BM,N}(U_i\setminus U_{i-1}, \sW(\sL|_{U_i\setminus U_{i-1}}))$ is a module for $\Ccoh_N(V_i\setminus V_{i-1}, \sW)$,  we have
 $\Chom^{\BM,N}(U_i\setminus U_{i-1}, \sW(\sL|_{U_i\setminus U_{i-1}}))_{\Q[e,e^{-1}]}=0$ for each $i$, and thus by the localization sequence, $\Chom^{\BM,N}(U, \sW(\sL|_{U}))_{\Q[e,e^{-1}]}=0$. Again by localization, this shows that 
 \[
 f_*:\Chom^{\BM,N}(E, \sW(\sL|_{E}))_{\Q[e,e^{-1}]}\to \Chom^{\BM,N}(E^0, \sW(\sL|_{E^0}))_{\Q[e,e^{-1}]}
 \]
 is an isomorphism, as claimed.

By the invertibility of $f_*$, we conclude from \eqref{align:formual} that
\begin{equation} \label{eq:pre-self-intersection}
  p^! = 0_{E,*} (- \cap e^N(\sE^0)^{-1} \cap e^N(\sE^1)),
\end{equation}
after applying $-\otimes_{\Z[e]}\Q[e,e^{-1}]$.

We consider the operations appearing in the factorization of $p^!$ in \eqref{eq:pre-self-intersection}. Noting that $E^\cl\simeq d^{-1}(E^1)\simeq \Spec\Sym^*(\sE^0/d(\sE^{-1}))$, the map  $0_{E,*}$ is an isomorphism  by \corref{cor:conc.-0-section} applied to the quotient sheaf  $\sF:=\sE^0/d(\sE^{-1})$, and we have already seen that the $N$-equivariant Euler classes of $\sE^0$ and $\sE^1$ are invertible. Thus,  $p^!$ is an isomorphism.  
\end{proof}

\begin{cor}  \label{cor:loc-htpy-inv} Let $X \to S$ be an $N$-equivariant morphism of derived Deligne-Mumford stacks with $N$-action such that the action of the restricted torus $T$ on $X$ is trivial. Let $\mathcal{L}$ be an $N$-equivariant invertible sheaf on $X$, and let  $\sE \in \Dperf^{N, \geq -1}(X)$ be such that $\sE^{\mathfrak{f}} \in \Dperf^{N, \geq 0}(X)$. Let  $p: E := \V_X(\mathcal{E}) \to X$ be the quasi-smooth projection. Then 
\[
p^!: \Chom^{\BM,N}(X/S, \sW(\sL))_{\Q[e, e^{-1}]}\to \Chom^{\BM,N}(E/S, \sW(p^*(\sL \otimes \det(\sE))_{\Q[e, e^{-1}]}.
\]
is an isomorphism.
\end{cor}

\begin{proof}
We  first reduce to the case where $[X/N]$ has the resolution property using the localization sequence, as we did in our proof of \thmref{thm:loc-htpy-inv}. We then follow the argument used in the proof of \cite[Prop.~A.10]{Khan-Intersection}, which reduces to the case of \thmref{thm:loc-htpy-inv} by induction on the Tor-amplitude of $\sE$. 
\end{proof}

\begin{constr}[Localized Euler class]  \label{constr:0!-euler-class}
Let $X$ be a derived Deligne-Mumford stack with $N$-action such that the action of the restricted torus $T$ is trivial. 
Take $\sE \in \Dperf^{N, \geq -1}(X)$ be such that $\sE^{\mathfrak{f}} \in \Dperf^{N, \geq 0}(X)$. Let $p: E := \V(\sE) \to X$ denote the projection and let $0_E$ denote its zero-section. 
\begin{enumerate}
\item \label{constr:zero-section-pull}
We define the \emph{localized Gysin pull-back along the zero-section}
\[
0_{E, \loc}^!:  \Chom^{\BM,N}(E/X, \sW)_{\Q[e,e^{-1}]} \to \Chom^{\BM,N}(X/X, \sW((\det \sE)^{-1}))_{\Q[e,e^{-1}]},
\]
as the inverse of $p^!$, which is invertible by \corref{cor:loc-htpy-inv}.\\
\item \label{constr:loc-euler-class}
The localized Euler class of $\sE$, denoted by $e^N_\loc(\sE)$, is defined as the image of $1 \in H^0_N(X, \sW)$ under the composite:
    \begin{align*}
    \Ccoh_N(X, \mathcal{W})_{\Q[e,e^{-1}]} 
    & \simeq \Chom^{\BM,N}(X/X, \mathcal{W})_{\Q[e,e^{-1}]} \\
    & \xrightarrow{0_*} \Chom^{\BM,N}(E/X, \mathcal{W})_{\Q[e,e^{-1}]} \\
    & \xrightarrow{0_\loc^!}  \Chom^{\BM,N}(X/X, \sW((\det \sE)^{-1}))_{\Q[e,e^{-1}]} \\
    & \simeq \Ccoh_N(X, \sW(\det \sE))_{\Q[e,e^{-1}]}.
    \end{align*}   
Note that since $0_*$ and $0_\loc^!$ are both invertible after localization, the localized Euler class $e^N_\loc(\sE) \in \Ccoh_N(X, \sW(\det \sE))_{\Q[e,e^{-1}]}$ is invertible.
\end{enumerate}
\end{constr}

\subsection{Localized Gysin pull-backs}\label{subsec:LocGysin} Having constructed Gysin pullbacks for the 0-section, in various settings,  and Gysin pullbacks for the case of a quasi-smooth morphism, we now construct a localized Gysin pullback for certain 2-quasi-smooth morphisms.
Using these Gysin pullbacks, we can define relative virtual fundamental classes.

\begin{defn}\label{def:QSRelVirtFundClass}
For a quasi-smooth $G$-equivariant morphism of derived Deligne-Mumford stacks, $f:X\to Y$, 
the relative $G$-equivariant virtual fundamental class $\eta^G_f \in \Chom^{\BM,G}(X/Y, \sW(\det L_f))$ is  defined as the image $f^!(1)$ of $1 \in H^0_G(Y,\sW)$ under the Gysin pull-back
\[
\Ccoh_G(Y, \sW) \simeq \Chom^{\BM,G}(Y/Y, \sW) \xrightarrow{f^!} \Chom^{\BM,G}(X/Y, \sW(\det L_f)).
\]
If $Y = S$, then $\eta^G_f \in \Chom^{\BM,G}(X, \sW(\det L_X))$
is the $G$-equivariant virtual fundamental class of $X$,  denoted by $\eta^G_X$. 
\end{defn}

Using \corref{cor:loc-htpy-inv} and \constrref{constr:0!-euler-class}, we can define pullbacks along certain special 2-quasi-smooth morphisms after localization and therefore define their relative virtual fundamental classes, extending the above definition. This follows the arguments of \cite[\S 2]{AKLPR-virloc}, which handles the torus-equivariant setting.

\begin{defn}\label{def:2QuasiSmooth}
A morphism $f:Y\to X$ of derived Deligne-Mumford stacks is {\em 2-quasi-smooth} if the cotangent complex
$L_f $ is in $\Dperf^{\geq -2}(X)$. 
\end{defn}

\begin{constr}[see \hbox{\cite[Construction 2.9]{AKLPR-virloc}}] \label{constr:Gysin}
    Let $S$ be a derived algebraic stack with $N$-action. Let $f: X \to Y$ be an $N$-equivariant morphism over $S$ of derived Deligne-Mumford stacks, where the $N$-action on $X$ is such that the restricted $T$-action is trivial. Suppose $f$ is 2-quasi-smooth, and that $L_f^{\mathfrak{f}} \in \Dperf^{N, \geq -1}(X)$. 
    
Let $\sN_f:=L_f[-1]$ and let $N_f:=\V_X(\sN_f)$ with projection $q:N_f \to X$ and 0-section $0_{N_f}:X\to N_f$. Note that 
$\sN_f$ is in $\Dperf^{N, \geq -1}(X)$ and $\sN_f^{\mathfrak{f}}$ is in $\Dperf^{N, \geq 0}(X)$. Thus, by \constrref{constr:0!-euler-class}\eqref{constr:zero-section-pull}, we have the well-defined pullback
\[
0^!_{N_f,\loc}: \Chom^{\BM,N}(N_f/S, \sW(q^* \sL))_{\Q[e,e^{-1}]}\to
   \Chom^{\BM,N}(X/S, \sW(f^*\sL \otimes \det L_f))_{\Q[e,e^{-1}]}.
 \]
 
 The construction of the specialization map for quasi-smooth morphisms of derived algebraic stacks given in \cite[Construction 3.4, Theorem 3.12, Theorem 3.13]{Khan-Intersection} has been extended to   locally finite type morphism of derived algebraic stacks in \cite[Constr.~2.2]{AKLPR-virloc}, using the recent derived deformation to the normal cone construction of Hekking-Khan-Rydh \cite[eq.~0.1]{HKR}. This gives us the specialization map
 \[
  \Chom^{\BM,N}(Y/S, \sW(\sL))   \xrightarrow{\sp_f} \Chom^{\BM,N}(N_f/S, \sW(q^* \sL)).
 \]

The \emph{localized Gysin pull-back} along $f$, $f^!_\loc$, is defined as the composite
\begin{align}
    \Chom^{\BM,N}(Y/S, \sW(\sL))_{\Q[e,e^{-1}]} & \xrightarrow{\sp_f} \Chom^{\BM,N}(N_f/S, \sW(q^* \sL))_{\Q[e,e^{-1}]}\\ 
   & \xrightarrow{0^!_{N_f,\loc}} 
   \Chom^{\BM,N}(X/S, \sW(f^*\sL \otimes \det L_f))_{\Q[e,e^{-1}]}, \notag   
\end{align} 

The \emph{localized relative virtual fundamental class} of $f$ is then defined as 
\begin{equation}
\eta^\loc_f := f_\loc^!(1) \in \Chom^{\BM,N}(X/Y, \sW(\det L_f))_{\Q[e,e^{-1}]},
\end{equation}
for $1 \in H^0_N(Y,\sW)$.
\end{constr}

\begin{rem}
If $f$ is  quasi-smooth in \constrref{constr:Gysin}, then the localized Gysin pull-back and localized  relative virtual fundamental class coincides with the localized versions of the quasi-smooth Gysin pullback of \defnref{def:QSGysin} and the relative virtual fundamental class of \defnref{def:QSRelVirtFundClass}.
\end{rem}

\begin{prop}[Properties of localized Gysin pull-back] \label{prop:localized Gysin}
Let $S$ be a derived algebraic stack with $N$-action.
Let $X \xrightarrow{f} Y \xrightarrow{g} Z$ be $N$-equivariant morphisms of derived Deligne-Mumford stacks with $N$-actions over $S$, let $h:= g \circ f$, and let $\sM$  be an $N$-equivariant invertible sheaf on $Z$.
Assume that the following conditions are satisfied
\begin{enumerate}
    \item The restricted $T$-action on $X$ is trivial.
    \item $g$ is quasi-smooth.
    \item $f$ is 2-quasi-smooth and $L_f^{\mathfrak{f}} \in \Dperf^{N, \geq -1}(X)$.
\end{enumerate}
Then $h$ is automatically $2$-quasi-smooth, $L_h^{\mathfrak{f}} \in \Dperf^{N, \geq -1}(X)$, and:
\begin{enumerate}
    \item \label{item:prop:localized Gysin: compatibile}
    There is a canonical identification  of maps from $\Chom^{\BM,N}(Z/S, \sW(\sM))$ to $\Chom^{\BM,N}(X/S, \sW(h^*\sM \otimes \det L_h))_{\Q[e,e^{-1}]}$:
    \[
    g^! \circ f^!_\loc \simeq h^!_\loc
    \]

    \item \label{item:prop:localized Gysin: excess}
    If $f$ is a closed immersion, then we have an excess intersection formula:
    \[
    f^!_\loc \circ f_* \simeq - \cap e^N_\loc(\sN_f).
    \]
\end{enumerate}
\end{prop}

\begin{proof}
    In the torus-equivariant setting, this is \cite[Prop.~2.12, Prop.~2.13]{AKLPR-virloc}. The proof for the $N$-equivariant case  follows from Constructions \ref{constr:Gysin}, \ref{constr:0!-euler-class}, using the functorialities of the specialization maps established in \emph{loc.\ cit.}. See the proofs in \emph{loc.\ cit.} for details.
\end{proof}

\section{Virtual localization formula}\label{sec:VirtLocFormula}
\subsection{T-fixed locus}

Let $X$ be a derived Deligne--Mumford stack with $N$-action,
and let $\pi: X \to [X/T]=:\sX$ denote the quotient map
for the restricted $T$-action. For a point $y\in |\sX|$, $\underline{\Aut}_{\mathcal X}(y)$ is the fiber of the inertia
group stack $I_{\mathcal X} \to \sX$, hence the function
$y \mapsto \dim (\underline{\Aut}_{\sX}(y))$
is upper semicontinuous on $\sX$.
Therefore, the subset of points $u \in |\sX|$ such that
$\dim (\underline{\Aut}_{\mathcal X}(u)) < 1$
is open in $|\sX|$.
Consequently, the subset of points
$x \in |X|$ such that
$\dim (\underline{\Aut}_{\mathcal X}(\pi(x))) < 1$
is open in $|X|$.
Since $X$ is Deligne-Mumford, it follows from \eqref{eq:stabses} that
\[
\dim\bigl(\St_X^T(x)\bigr)
=
\dim\bigl(\underline{\Aut}_{\mathcal X}(\pi(x))\bigr).
\]

\begin{defn}[Reduced $T$-fixed locus]
The \emph{reduced $T$-fixed locus} of $X$, denoted $X^T_{\red}$,
is defined to be the reduced closed substack of $X$ whose underlying
topological space $|X^T_{\red}|$ consists of those points
$x\in|X|$ for which the $T$-stabilizer
\(\St_X^T(x)\subseteq T_{k(x)}\) at $x$ is the entire group $T_{k(x)}$.
Equivalently, this is the locus where
\[
\dim\bigl(\underline{\Aut}_{\mathcal X}(\pi(x))\bigr)
=
\dim\bigl(\St_X^T(x)\bigr)
\ge 1,
\]
which is therefore a closed condition.

Since $N$ is the normalizer of $T$, $N$ acts on $T$ by conjugation, which thus induces an action of $N$ on the quotient stack $[X/T]$. 
Therefore, for any $l$-valued point $x \in |X|$ and any $c \in N(l)$, 
we have an $l$-valued point $c(x) \in |X|$, 
and we obtain a commutative diagram of group schemes over $l$:
\[
\begin{tikzcd}
\underline{\Aut}_{\sX}(\pi(x))
  \ar[r, "c", "\simeq"']
  \ar[d, "\rho"]
& 
\underline{\Aut}_{\sX}(\pi(c(x)))
  \ar[d, "\rho'"] \\
T_{l} \ar[r, "c", "\simeq"'] & T_{l}
\end{tikzcd}
\]
By definition, $x \in |X^T_{\red}|$ if and only if $\rho$ is surjective. Since the horizontal arrows are isomorphisms, this holds if and only if $\rho'$ is surjective, i.e. if and only if $c (x) \in |X^T_{\red}|$. Consequently, the underlying topological space $|X^T_{\red}|$ is invariant under the action of $N$.
\end{defn}

A reparametrization of a rank $1$ split torus $T$ is a surjective group
homomorphism $T' \twoheadrightarrow T$, where $T' \simeq T$ is again a
rank $1$ split torus. Therefore, reparametrizations of $T$ correspond to
nonzero integers $n \in \Z$.
For a derived algebraic stack $X$ with an $N$-action, we define the
homotopy $T'$-fixed locus for any reparametrization
$T' \twoheadrightarrow T$ of the torus $T$ as follows.

\begin{defn}[Homotopy $T'$-fixed locus]
Let $X$ be a derived algebraic stack over a field $S=\Spec(k)$, equipped with an $N$-action over the trivial $N$-action on $S$.
Let $T' \twoheadrightarrow T$ be a reparametrization of the torus $T \subseteq N$.
The \emph{homotopy $T'$-fixed locus} of $X$, denoted $X^{hT'}$, is the  derived algebraic stack over $S$ defined as the Weil restriction of the morphism $[X/T'] \to BT'$ induced by the restricted $T'$-action on $X$, along the map $BT' \to S$, with $S$ given the trivial $T'$-action.  
\end{defn}
See \cite[A.14--A.18]{AKLPR-virloc} for equivalent definitions, e.g., $X^{hT'}$ is the stack of $T'$-equivariant maps $S\to X$, $\underline{\Map}^{T'}_S(S, X)$. Forgetting the $T'$-equivariant condition gives the natural map $\epsilon_{T'}\colon X^{hT'}\to \underline{\Map}_S(S, X)=X$. 

Since $N$ is the normalizer of $T$ and $\Aut_\Grp(T') \simeq \Aut_\Grp(T) \simeq \mathbb{Z}/2$, the conjugation action of $N$ on $T$ lifts to a compatible action of $N$ on $T'$. This gives us as above an action of $N$ on $BT'$ and on $[X/T']$, and the canonical morphisms $[X/T'] \to BT'$ and $BT' \to S$ are $N$-equivariant. Consequently, the Weil restriction $X^{hT'}$ carries a natural $N$-action with the restricted $T'$-action being trivial, such that the map
$\epsilon_{T'} \colon X^{hT'} \to X$ is $N$-equivariant.

\begin{lem} \label{lem:reparametrization=T-fixed}
Let $X$ be a derived Deligne-Mumford stack over $\Spec(k)$ with an $N$-action. 
For any reparametrization $T' \twoheadrightarrow T$, the $N$-equivariant morphism $\epsilon_{T'}: X^{hT'} \to X$ is a closed immersion. Moreover, there exists a reparametrization $T' \twoheadrightarrow T$ such that $|X^{hT'}| = |X^T_\red|$.
\end{lem}

\begin{proof}
    For the first part,   the map $\epsilon_{T'}: X^{hT'}\to X$ is shown  to be a closed immersion in \cite[Prop.~A.23]{AKLPR-virloc}. 
    
We now show that there is a reparametrization $T' \twoheadrightarrow T$ such that $|X^{hT'}| = |X^T_\red|$. Let $l\supset k$ be a field extension of $k$, endowed with the trivial $T$-action. We have
\[
\Map_{BT}(BT, [X/T])(l)=\Map^T(\Spec l, X),
\]
so a point $x:\Spec l\to X$,  gives rise to a point $\Spec l\to X^{hT}$ by specifying a section 
$\bar{x}:[\Spec l/T]\to [X/T]$  of $[X/T]\to BT$ over $[\Spec l/T]\to BT$ that makes the diagram
\[
\xymatrix{
\Spec l\ar[d]^x\ar[rr]&&[\Spec l/T]\ar[d]\ar[dl]^{\bar{x}} \\
X\ar[r]& [X/T]\ar[r]&BT\\
}
\]
commute. The section $\bar{x}$ defines a splitting of the map $\rho_x:\underline{\Aut}_{[X/T]}(x)\to T_l$, so $\rho_x$ is surjective and thus $x$ is a point of $|X^T_{\red}|$.

The reparametrization $T' \to T$ induces a cartesian square:
\begin{equation} \label{eq:cartesian}
   \begin{tikzcd}
    {[X/T']} \ar{r} \ar{d} & BT' \ar{d} \\
    {[X/T]} \ar{r} & BT.
\end{tikzcd} 
\end{equation}
As noted above, an $l$-point in $X^{hT}$ is a section of  $[X/T] \to BT$ over $[\Spec l/T]\to BT$, and similarly for $T'$. Since the  square \eqref{eq:cartesian} is cartesian, each section $[\Spec l/T]\to [X/T]$ over $[\Spec l/T]\to BT$ lifts uniquely to a section $[\Spec l/T']\to [X/T']$ over $[\Spec l/T']\to BT'$.   We thus
obtain an induced map
$X^{hT} \to X^{hT'}$, which is an open and closed immersion by
\cite[Prop.~A.38~(i)]{AKLPR-virloc}; as above, forgetting the $T'$-action gives us a closed immersion $\epsilon_{T'}: X^{hT'}\to X$.

Therefore, we obtain canonical inclusions of closed subsets of $|X|$:
\[
|X^{hT}| \subseteq |X^{hT'}| \subseteq |X^{T'}_{\red}|.
\]
Furthermore, since the square \eqref{eq:cartesian} is cartesian, the square
\[
\begin{tikzcd}
\underline{\Aut}_{[X/T']}(x) \ar{r}{\rho'_x} \ar[d, two heads]
    & T'_{l} \ar[d, two heads] 
    \\
     \underline{\Aut}_{[X/T]}(x) \ar{r}{\rho_x}
    & T_{l} .
\end{tikzcd}
\]
is a pullback square, so, noting that $T'_l$ and $T_l$ are both isomorphic to $\G_{m,l}$, $\rho_x$ is surjective if and only if $\rho'_x$ is so. Thus $|X^{T'}_{\red}|=|X^{T}_{\red}|$ and we have inclusion of closed subsets
\[
|X^{hT}| \subseteq |X^{hT'}| \subseteq |X^{T}_{\red}|.
\]

For the second part, given any $l$-valued point $x \in |X|$, suppose that $x \in |X^T_{\red}|$, i.e., the map
$\underline{\Aut}_{[X/T]}(x) \to T_{l}$ is an epimorphism of group schemes over $l$.
By \cite[Pg.~153, Cor.~1]{Borel}, the group
$\underline{\Aut}_{[X/T]}(x)$ contains a torus $T''$ such that the induced map
$T'' \to T$ is an isogeny.
Hence $T''$ is a reparametrization of $T$, and we obtain a commutative diagram
of algebraic groups over $l$:
\[
\begin{tikzcd}
     \underline{\Aut}_{[X/T'']}(x) \ar{r} \ar[d, two heads]
    & T''_{l} \ar[d, two heads] \ar{r} \ar[dl]
    & 1\\
    \underline{\Aut}_{[X/T]}(x) \ar{r}
    & T_{l} \ar{r}
    & 1.
\end{tikzcd}
\]

Since the square is cartesian, we obtain a group-theoretic section
$T''_{l} \to \underline{\Aut}_{[X/T'']}(x)$.
Therefore, the point $x$ lifts to a point of $|X^{hT''}|$. Similarly, if $T'''\to T''$ is an isogeny, we see that $x$ also lifts to a point of $|X^{hT'''}|$.

Letting $|X^{T}_{\red}|_1,\ldots, |X^{T}_{\red}|_s$ be the (finitely many) irreducible components of $|X^{T}_{\red}|$. Taking  $x$ above be the generic point of $|X^T_{\red}|_i$, there is thus a reparametrization $T_i\to T$ such that the closed subset  $|X^{hT_i}|$ of $|X^{T}_{\red}|$ contains $|X^T_{\red}|_i$.  Letting $T'\to T$ be a reparametrization dominating the reparametrizations $T_i\to T$, $i=1,\ldots, s$, the closed subset 
$|X^{hT'}|$ of $|X^T_{\red}|$ contains each  $|X^T_{\red}|_i$, that is, 
\[
|X^T_{\red}| = |X^{hT'}|.
\]   
\end{proof}

\begin{rem} \label{rem:cotangent-complex}
Let $X$ be a derived Deligne--Mumford stack over $k$ with an $N$-action.
For any reparametrization $T' \twoheadrightarrow T$, the cotangent complex of
$X^{hT'}$ is given by
\begin{equation}\label{eq:cotangent-fixed}
L_{X^{hT'}} \simeq (\epsilon^*L_X)^{\mathfrak{f}},
\end{equation}
where $\epsilon \colon X^{hT'} \to X$ is the $N$-equivariant closed immersion of \lemref{lem:reparametrization=T-fixed} and $L_X$ denotes the $N$-equivariant cotangent complex of $X$ over $k$.
Moreover, the relative cotangent complex of $\epsilon$ is given by
\begin{equation}\label{eq:relative-cotangent}
L_\epsilon \simeq (\epsilon^*L_X)^{\mathfrak{m}}[1].
\end{equation}
Both statements follow from \cite[Cor.~A.31]{AKLPR-virloc}.
Therefore, if $X$ is quasi-smooth, then
$X^{hT'}$ is quasi-smooth and
$\epsilon$ is a $2$-quasi-smooth closed immersion with
$L_\epsilon^{\mathfrak{f}} \simeq 0$.

We define  the {\em conormal complex} of the map $\epsilon$ as $\sN_\epsilon:=L_\epsilon[-1] \simeq (\epsilon^*L_X)^{\mathfrak{m}}$, so $\sN_\epsilon$ is a perfect complex of Tor-amplitude $\ge-1$.
\end{rem}

\subsection{Virtual localization}

\begin{thm}[Virtual localization formula]\label{thm:VirtLoc}
Let $X$ be a quasi-smooth, derived Deligne-Mumford stack over $k$ with an $N$-action. Let $L_X$ denote the $N$-equivariant cotangent complex of $X$ over $k$. 

Then there exists a reparametrization $T' \twoheadrightarrow T$ of $T$ such that:
\[
\eta^N_X = \epsilon_* (\eta^N_{X^{hT'}} \cap e^N_\loc(\sN_\epsilon)^{-1})
\]
in $\Chom^{\BM,N}(X, \sW(\det L_X))_{\Q[e,e^{-1}]}$,
where $\epsilon: X^{hT'} \to X$ denotes the canonical $N$-equivariant closed immersion, and $\sN_\epsilon:=L_\epsilon[-1]$ is the associated conormal complex.  
\end{thm}

\begin{proof}
Let $\sL = \det L_X$.
By \lemref{lem:reparametrization=T-fixed}, there exists a reparametrization
$T' \twoheadrightarrow T$ of $T$ such that the $N$-equivariant closed immersion
$\epsilon \colon X^{hT'} \to X$ has open complement $X \setminus X^T_{\red}$.
The Witt concentration Theorem \ref{thm:Witt-concentration} implies that there
exists a non-constant homogeneous polynomial $P \in \Z[e]$ such that
\[
\epsilon_* \colon
\Chom^{\BM,N}(X^{hT'}, \sW(\epsilon^* \sL))[P^{-1}]
\longrightarrow
\Chom^{\BM,N}(X, \sW(\sL))[P^{-1}]
\]
is invertible.

Let $\beta \in \Chom^{\BM,N}(X^{hT'}, \sW(\epsilon^* \sL))[P^{-1}]$
be such that 
\[
\eta^N_X = \epsilon_*(\beta)
\]
in $\Chom^{\BM,N}(X, \sW(\sL))[P^{-1}]$.

Let $f: X \to \Spec(k)$ and $g: X^{hT'} \to \Spec(k)$ be the structure maps.
Since $X$ is quasi-smooth, $X^{hT'}$ is quasi-smooth by
\eqref{eq:cotangent-fixed}.
Moreover, since $\epsilon$ is $2$-quasi-smooth with
$L_{\epsilon}^{\mathfrak{f}} \simeq 0$ by \eqref{eq:relative-cotangent},
it follows from \propref{prop:localized Gysin}
\eqref{item:prop:localized Gysin: compatibile} that
\[
\eta^N_{X^{hT'}} = g^!(1)
\simeq \epsilon_\loc^! (f^!(1))
= \epsilon_\loc^!(\eta^N_X)
= \epsilon_\loc^!(\epsilon_*(\beta))
\]
in
\(
\Chom^{\BM,N}(X^{hT'}, \sW( \det (\epsilon^*L_X)^\mathfrak{f}))_{\Q[e,e^{-1}]}.
\)

Moreover, since $\epsilon$ is a closed immersion, by
\propref{prop:localized Gysin}
\eqref{item:prop:localized Gysin: excess}, we have
\[
\eta^N_{X^{hT'}}
\simeq \epsilon_\loc^!(\epsilon_*(\beta))
\simeq \beta \cap e^N_\loc(\sN_\epsilon).
\]

Since $\sN_\epsilon \in \Dperf^{N,[-1,0]}(X^{hT'})$, the $N$-equivariant Euler
class $e^N_\loc(\sN_\epsilon)$ is invertible in $\Chom^{\BM,N}(X^{hT'}, \sW(\det \sN_{\epsilon}))_{\Q[e,e^{-1}]}$ by
\constrref{constr:0!-euler-class}
\eqref{constr:loc-euler-class}.
Therefore, $\beta \simeq
\eta^N_{X^{hT'}} \cap e^N_\loc(\sN_\epsilon)^{-1}$.
\end{proof}

\begin{rem} Identifying
\(
\sN_\epsilon = L_\epsilon[-1] \simeq (\epsilon^*L_X)^{\mathfrak{m}}
\)
by \eqref{eq:relative-cotangent},  we may rewrite the virtual localization formula as
\[
\eta^N_X
= \epsilon_*\bigl(
\eta^N_{X^{hT'}}
\cap e^N_\loc\bigl((\epsilon^*L_X)^{\mathfrak{m}}\bigr)^{-1}
\bigr)
\]
in
\(
\Chom^{\BM,N}(X, \sW(\sL))_{\Q[e,e^{-1}]}.
\)
\end{rem}

\printbibliography

\end{document}